\documentclass[12pt, reqno]{amsart}

\usepackage{amsmath, amsthm, mathtools}
\usepackage{fontspec}
\usepackage[xcharter]{newtxmath}
\usepackage{dsfont}
\usepackage{natbib}
\usepackage{enumitem}
\usepackage[svgnames]{xcolor}
\usepackage[citecolor=blue, colorlinks=true, linkcolor=blue]{hyperref}
\usepackage[capitalise,noabbrev]{cleveref}  
\usepackage{aliascnt}  
\usepackage[left=1.25in, right=1.25in, top=1.0in, bottom=1.15in,
    includehead, includefoot]{geometry}

\renewcommand{\baselinestretch}{1.25}
\setlist[enumerate]{itemsep=2pt,topsep=3pt}
\setlist[itemize]{itemsep=2pt,topsep=3pt}
\setlist[enumerate,1]{label={\upshape (\roman*)}}

\renewcommand{\leq}{\leqslant}
\renewcommand{\geq}{\geqslant}
\renewcommand{\phi}{\varphi}
\renewcommand{\epsilon}{\varepsilon}

\DeclareMathOperator*{\argmax}{arg\,max}

\newcommand{\1}{\mathds{1}}
\newcommand{\RR}{\mathbb{R}}
\newcommand{\NN}{\mathbb{N}}
\newcommand{\EE}{\mathbb{E}}
\newcommand{\TT}{\mathbb{T}}

\newcommand{\diff}{\mathop{}\!\mathrm{d}}
\newcommand{\setntn}[2]{\{ #1 : #2 \}}

\newcommand{\Xsf}{\mathsf X}
\newcommand{\Asf}{\mathsf A}
\newcommand{\Gsf}{\mathsf G}
\newcommand{\Ysf}{\mathsf Y}
\newcommand{\Zsf}{\mathsf Z}
\newcommand{\Usf}{\mathsf U}
\newcommand{\Esf}{\mathsf E}

\newcommand{\Msf}{\mathsf M}
\newcommand{\Nsf}{\mathsf N}
\newcommand{\kK}{\mathcal{K}}
\newcommand{\bX}{b\Xsf}
\newcommand{\bmX}{bm\Xsf}
\newcommand{\bcX}{bc\Xsf}

\newcommand{\navy}[1]{\textcolor{Navy}{\textit{#1}}}

\theoremstyle{plain}
\newtheorem{theorem}{Theorem}[section]
\newaliascnt{corollary}{theorem}
\newtheorem{corollary}[corollary]{Corollary}
\aliascntresetthe{corollary}
\newaliascnt{lemma}{theorem}
\newtheorem{lemma}[lemma]{Lemma}
\aliascntresetthe{lemma}
\newaliascnt{proposition}{theorem}
\newtheorem{proposition}[proposition]{Proposition}
\aliascntresetthe{proposition}

\theoremstyle{definition}
\newaliascnt{definition}{theorem}

\aliascntresetthe{definition}
\newaliascnt{assumption}{theorem}

\aliascntresetthe{assumption}
\newaliascnt{example}{theorem}
\newtheorem{example}[example]{Example}
\aliascntresetthe{example}
\newaliascnt{remark}{theorem}
\newtheorem{remark}[remark]{Remark}
\aliascntresetthe{remark}

\crefname{lemma}{Lemma}{Lemmas}
\crefname{corollary}{Corollary}{Corollaries}
\crefname{proposition}{Proposition}{Propositions}
\crefname{definition}{Definition}{Definitions}
\crefname{assumption}{Assumption}{Assumptions}
\crefname{example}{Example}{Examples}
\crefname{remark}{Remark}{Remarks}

\begin{document}

\title[Dynamic Programming under Long Run Discount Conditions]{A General Theory of Dynamic Programming \\ under Long Run Discount Conditions}

\author{Chengyuan Peng}
\address{Research School of Economics, Australian National University}
\email{chengyuanp2022@gmail.com}

\author{John Stachurski}
\address{National Graduate Institute for Policy Studies (GRIPS)}
\email{j-stachurski@grips.ac.jp}

\author{Chien-Hsiang Yeh}
\address{Research School of Economics, Australian National University}
\email{chien.yeh@anu.edu.au}

\begin{abstract}
    In many economic and financial models, discount rates depend on the 
    economic environment and the choices of individual agents. This paper 
    develops a unified theory of dynamic programming
    that accommodates state- and action-dependent discount rates. We provide
    long-run discount restrictions under which
    an optimal policy exists, Bellman's principle of optimality holds, and value
    and policy iteration converge geometrically.  The theory is formulated for
    abstract dynamic programs, which allows it to cover a wide range of
    preference structures, as well as formulations designed for Q-learning and
    structural estimation. The method extends to unbounded rewards via weighted
    supremum norms.  Applications include firm investment, renewable resources
    and endogenous patience.
\end{abstract}

\maketitle

\section{Introduction}\label{s:intro}

The discount rates used by firms and households vary over time,
influenced by events, circumstances and choices.  These ideas are represented in recent quantitative work. 
State-dependent discount rates appear in models of wealth inequality and
macroeconomic fluctuations \citep{krusell1998income, hubmer2020sources,
toda2019wealth, cao2020recursive}, asset pricing
\citep{albuquerque2016valuation, schorfheide2018identifying}, and monetary
policy \citep{hills2019effective}. In models of endogenous time preference,
patience depends on choices and endogenous states, such as consumption, wealth,
or resources invested in becoming more patient \citep{uzawa1968time,
epstein1983stationary, obstfeld1990intertemporal, becker1997endogenous,
stern2006endogenous, erol2011existence}.  Discount rates that depend on actions
are often used in small open economy models \citep{mendoza1991real,
schmittgrohe2003closing}.  In models of health investment, survival
probabilities, and hence effective discount factors, depend on health spending
\citep{hall2007value, hugonnier2013health, yogo2016portfolio,
fonseca2021accounting}.

In this paper we present a general theory of dynamic programming and optimal
decisions that is intended to accommodate this broad and rapidly expanding literature. Our
theory is built around a discount operator $D$, where $(D^n g)(x)$ can be viewed as the present
value of a payoff $g$ received $n$ periods from now, contingent on the current
state $x$.  We call a dynamic program \navy{uniformly $D$-contracting} if its
policy operators are all controlled by $D$ in a sense made precise below, and,
in addition, $\rho(D) < 1$, where $\rho(D)$ is the cone spectral radius of $D$
from nonlinear Perron--Frobenius theory. Our main results show that, for such
programs, each policy defines a unique lifetime value, an optimal policy exists,
the optimal value function is finite, uniquely defined, and the unique solution to
the Bellman equation in the value space, Bellman's principle of optimality
holds, and value function iteration, optimistic policy iteration and Howard
policy iteration all converge at geometric rates (\cref{t:adp} and
\cref{t:adpreg}). 

On the one hand, to maximize generality, we establish our results in the abstract
setting of \cite{sargent2025siam}, where a dynamic program is viewed as a family
of policy operators acting on a space of candidate value functions. This allows
us to cover recursive preference models, adversarial agents, ambiguity-averse
decision making, and other settings with nonlinear aggregators. On the other
hand, we aim to provide sharp results for more standard types of applications. For example,
\cref{t:main} specializes our results to additively separable decision
processes. In this setting, the long-run discount condition says that at some
finite horizon, the present value of a unit payoff is uniformly less than one
across current states. We show that this condition is equivalent to $\rho(D) < 1$.

In terms of discounting, the conditions that we impose in our main theorems
cannot be substantially weakened. For example, in \cref{ss:finite} we show that,
for models with finitely many states and actions and positive rewards, our
discount condition holds if and only if maximal lifetime value is finite at
every state. Thus, when the condition fails, the problem is not well posed: some
policy yields infinite lifetime value from at least one state.

Our work builds on several strands of the literature. While time-varying
discount rates do not appear in traditional treatments of dynamic programming
\citep{blackwell1965discounted, denardo1981dynamic, stokey1989recursive,
puterman2005markov}, they are easily handled if we are willing to assume that
$\sup_t \beta_t < 1$ with probability one, where $(\beta_t)_{t \geq 0}$ is the
discount factor process. With such a uniform bound, one can easily extend the
standard contraction-based theory of infinite-horizon dynamic programming.
Several authors have followed this approach (see, e.g.,
\cite{epstein1983stationary, mendoza1991real, schmittgrohe2003closing,
strulik2012patience, cao2020recursive, jasso2024constrained}). 

For many important problems, however, this assumption is too strict.  First,
interest rates can be negative \citep{heider2019life, eggertsson2024negative},
so that the discount factor implied by market prices exceeds one in some states.
Second, a large range of dynamic programs omit discounting (i.e., they set $\beta_t \equiv
1$), either because time is not significant
\citep{wald1947sequential, arrow1949bayes,
shiryaev2007optimal,bertsekas1991analysis, bertsekas2022abstract}, or because
the problems are inherently static, such as those involving the division of labor, production
networks, optimal location and production chains \citep{hsu2014optimal, tyazhelnikov2022production,
kikuchi2021coase}.  Third, normalizing homogeneous dynamic programs by an endogenous scale variable
can generate action-dependent effective discount factors that exceed one under some feasible choices
\citep{alvarez1998dynamic, jovanovic2025robert}.  Fourth, high discount factors can arise in models
of endogenous discounting, such as when societal consumption is sufficiently far
below its steady-state level \citep{choi2008endogenous}, and the rate of time
preference can become negative in models of investment in patience
\citep{gong2020self}.

In order to handle such settings, some researchers have developed optimality
conditions that allow $\beta_t \geq 1$ in at least some states
\citep{bertsekas1991analysis, ma2020income, toda2021perov,
stachurski2021dynamic, bloise2023dont}. However, these conditions have
significant gaps.   Some studies, such as \cite{toda2021perov} and
\cite{stachurski2021dynamic}, treat only discount factor processes driven by
exogenous Markov states, thereby excluding many of the applications listed
above. Others require the existence of a ``terminal state'' that is reachable,
absorbing, and attracts zero costs (or rewards) after entry
\citep{veinott1969discrete, bertsekas1991analysis, james2006analysis}.

A closely related paper is \cite{bloise2023dont}, who apply a spectral radius
condition to the Bellman operator (rather than the policy operators, as we have
done).  While \cite{bloise2023dont}
focus on settings where recursive utility specifications can
lead to multiple notions of lifetime value from a given policy and study their
implications, our
conditions imply that lifetime values of policies are always unique.  Although
this precludes analysis of multiplicity, it
allows us to develop sharper optimality results for dynamic programming.  In
particular, over and above the results obtained in \cite{bloise2023dont}, we
prove that, under our conditions, lifetime values of policies are uniquely
determined and globally attracting, that Bellman's principle of optimality holds
(optimal policies are exactly characterized by the Bellman
equation), and that value function iteration, Howard policy iteration, and
optimistic policy iteration all converge to the optimal value function at
geometric rates.

Additional value-added is provided via sufficient conditions under which the relevant
spectral radius conditions hold.  In particular, we show that, under natural
monotonicity and homogeneity conditions that are similar to (but slightly weaker
than) those used in \cite{bloise2023dont}, the restriction $\rho(D) < 1$ reduces
to the statement that, for some future date $n$, a unit payoff discounted by
this operator has present value less than one.  Based on this fact, we then
provide a probabilistic characterization of the long-run discount condition
$\rho(D) < 1$ in terms of the expected $n$-step discount factors.  This
characterization extends more specialized ideas found in
\cite{stachurski2021dynamic} and provides intuition and direct methods for
testing the condition, none of which involve computing the operator norm. When
$D$ is linear, our conditions are analogous to the existence of a positive
long-run yield in the sense of \cite{hansen2009long}.

Another advantage of our theory is that the core results are
presented in the setting of \cite{sargent2025siam}, which allows us to directly
handle Bellman equations that do not follow the traditional ``max on the
outside'' ordering, including Q-factor and expected value equations used in
reinforcement learning and structural estimation \citep{watkins1989learning,
rust1987optimal, rust1994structural, hotz1993conditional,
iskhakov2016comment, kochenderfer2022algorithms}.  In
fact these nonstandard Bellman equations have a long history in economic
analysis (see, e.g., \cite{jovanovic1982selection, hopenhayn1992entry}).

\cite{peng2026dynamic} and \cite{peng2026contractivity} also operate in the
general framework of \cite{sargent2025siam}. They consider dynamic programs that
fail to be one-step contractions and, as such, could potentially be used to
handle state- and action-dependent discounting. However, their optimality
results require a greedy policy to exist for every element of the value space,
which excludes many very standard economic and financial problems. 
They also require order
completeness properties that can fail in economic applications. In contrast, our
sufficient conditions are simple and widely applicable in economics and finance.
In addition, we provide sharper optimality and convergence results for
algorithms.

Finally, by allowing discounting to depend on actions, we connect to and can
potentially unify problem classes that are usually treated separately. For
example, consider an optimal stopping problem, where the agent must choose
between two possible distributions as the source of a given sequence of
observations, or request one more draw \citep{wald1947sequential,
arrow1949bayes}. Such problems are usually modeled by setting the discount factor
to one. Our approach suggests an alternative view: a discount factor of one
while the agent continues, and a discount factor of zero when the agent stops
(since no payoffs are received after stopping).  Under this perspective, the
problem becomes one of action-dependent discounting. Shortest path problems
\citep{bertsekas1991analysis} can be viewed in a similar way, with stopping
understood as moving to a terminal node.  While these kinds of problems have
traditionally been treated separately from discounted problems, our
framework permits unification, since the discounting structure just described is
action-dependent and, under natural conditions, uniformly $D$-contracting. 

The rest of the paper is structured as follows.  \cref{s:disc} introduces
discount operators and $D$-contractions.  \cref{s:dp} develops the abstract
theory and states the main results.  \cref{s:kernel} specializes them to additively
separable decision processes and characterizes the long-run discount condition.
\cref{s:special} treats special cases and extensions, including Q-factor
formulations and unbounded rewards. \cref{s:egs} presents applications.  Proofs
of the main results are collected in the appendix.

\section{Discount Operators}\label{s:disc}

This section introduces the discounting framework that underlies our results.
After fixing notation, \cref{ss:do} introduces discount operators and uses them
to define $D$-contractions, the class of maps controlled by a discount operator. 
\cref{ss:fp} then establishes fixed-point results that form the basis of the
optimality and convergence results in \cref{s:dp}.

\subsection{Terminology and notation}\label{ss:tn}

Throughout, $\Xsf$ and $\Asf$ are separable metric spaces, called the \navy{state
space} and the \navy{action space}.  We write $\bX$ for the set of all
bounded functions from $\Xsf$ to $\RR$, $\bmX$ for the Borel measurable
functions in $\bX$, and $\bcX$ for the continuous functions in $\bmX$.  All
three spaces are paired with the supremum norm $\|\cdot\|$ and the pointwise
partial order $\leq$.  The space $\bX$ is a Banach space, and $\bmX$ and
$\bcX$ are closed subspaces of $\bX$.  For any set $\Msf$ of
real-valued functions, $\Msf_+$ denotes its nonnegative elements.  The symbol $\1$
denotes the function that is identically equal to one on its domain.

Let $\Msf$ and $\Nsf$ be sets of real-valued functions, each with the
pointwise order $\leq$.  A map $S \colon \Msf \to \Nsf$ is called \navy{order preserving} if $v \leq
w$ implies $Sv \leq Sw$.

Let $\Msf$ be a subset of $\bmX$ and let $S$ be a self-map on $\Msf$.  Given
$\beta \in [0, 1)$, we say that $S$ is \navy{sup-norm contracting with respect
to $\beta$} if $\|Sv - Sw\| \leq \beta \|v - w\|$ for all $v, w \in \Msf$.  We
say that $S$ is \navy{eventually sup-norm contracting} if $S^n$ is sup-norm
contracting with respect to some $\beta \in [0, 1)$ for some $n \in \NN$.
We call $S$ \navy{globally stable} on $\Msf$ if $S$
has a unique fixed point $\bar u$ in $\Msf$ and $S^k u \to \bar u$ for every
$u \in \Msf$.  If, in addition, there exist $K < \infty$ and $\gamma \in (0,
1)$ such that $\|S^k u - \bar u\| \leq K \gamma^k \|u - \bar u\|$ for all $u
\in \Msf$ and $k \geq 0$, we say that $S$ \navy{converges geometrically} on
$\Msf$.

\subsection{Discount operators and \texorpdfstring{$D$}{D}-contractions}\label{ss:do}

A map $D \colon \bX_+ \to \bX_+$ is called \navy{positively homogeneous} if
$D(\alpha g) = \alpha D g$ for all $g \in \bX_+$ and $\alpha \geq 0$.  In this
paper, a \navy{discount operator} is an order preserving and positively
homogeneous map $D \colon \bX_+ \to \bX_+$.  For such a map, let
\begin{equation*}
    \|D\| \coloneqq \sup \setntn{\|D g\|}{g \in \bX_+, \; \|g\| \leq 1}
    \quad \text{and} \quad
    \rho(D) \coloneqq \lim_{k \to \infty} \|D^k\|^{1/k}.
\end{equation*}
The quantity $\|D\|$ is the \navy{cone norm} of $D$, the analogue of the operator
norm for order preserving, positively homogeneous maps on $\bX_+$, and
$\rho(D)$ is the \navy{cone spectral radius} from nonlinear
Perron--Frobenius theory \citep[see, e.g.,][]{lemmens2012nonlinear}.  When $D$
is a positive linear operator on $\bX$, $\|D\|$ is its operator norm and
$\rho(D)$ is its usual spectral radius.\footnote{Positivity yields $|D g| \leq
D |g|$, so the operator norm of $D$ on $\bX$ equals its cone norm.  As a result,
Gelfand's formula gives the spectral radius of $D$ as $\lim_k
\|D^k\|^{1/k}$.} \Cref{ss:test} provides direct methods to compute $\rho(D)$.

Let $D$ be a discount operator and let $\Msf$ be a subset of $\bmX$. In what
follows, a self-map $S$ on $\Msf$ is called \navy{$D$-contracting} on $\Msf$ if
$\rho(D) < 1$ and
\begin{equation}\label{eq:dc}
    |S v - S w| \leq D |v - w|
    \quad \text{for all } v, w \in \Msf.
\end{equation}

The condition $\rho(D) < 1$ is discussed in \cref{ss:test}.

The next two examples show that sup-norm contractions and Perov contractions
are both special cases of $D$-contractions, obtained from particular choices of
the discount operator $D$.  The third gives a convenient
sufficient condition for $D$-contractivity.

\begin{example}[Sup-norm contractions]\label{eg:supnorm}
    Let $S$ be a self-map on $\Msf$ that is sup-norm contracting with respect
    to some $\beta \in [0, 1)$.  We claim that $S$ is $D$-contracting for $D$
    defined by $D g \coloneqq \beta \|g\| \, \1$.  Indeed, $D$ is order
    preserving and positively homogeneous, and $D^k \1 = \beta^k \1$, so
    $\rho(D) = \beta < 1$.  Also, for $v, w \in \Msf$,
    \begin{equation*}
        |S v - S w| \leq \|S v - S w\| \, \1 \leq \beta \|v - w\| \, \1 = D|v - w|.
    \end{equation*}
\end{example}

\begin{example}[Perov contractions]\label{eg:perov}
    Let $\Xsf = \Ysf \times \Zsf$ with $\Zsf$ finite, and define the
    vector-valued metric $d(v, w) \coloneqq (d_z(v, w))_{z \in \Zsf}$ on
    $\Msf$ by $d_z(v, w) \coloneqq \sup_y |v - w|(y, z)$.  Let $S$ be a Perov
    contraction on $\Msf$ \citep{perov1964cauchy}, so that $d(S v, S w) \leq
    \Lambda d(v, w)$ for all $v, w \in \Msf$, where $\Lambda$ is a nonnegative
    $\Zsf \times \Zsf$ matrix with $\rho(\Lambda) < 1$.  We claim that $S$ is
    $D$-contracting for $D$ defined by
    \begin{equation*}
        (D g)(y, z) \coloneqq \sum_{z' \in \Zsf} \Lambda(z, z') \sup_{y' \in \Ysf} g(y', z')
        \qquad (g \in \bX_+).
    \end{equation*}
    Indeed, $D$ is order preserving and positively homogeneous, $D^n \1$ is
    the function $(y, z) \mapsto (\Lambda^n \1)(z)$, and $\|\Lambda^n \1\| =
    \|\Lambda^n\|$ in the maximum row sum norm, so $\rho(D) = \rho(\Lambda) <
    1$ by Gelfand's formula.  Also, $(D|v - w|)(y, z) = (\Lambda d(v, w))(z)$,
    so
    \begin{equation*}
        |S v - S w|(y, z) \leq d_z(S v, S w) \leq (\Lambda d(v, w))(z) = (D|v - w|)(y, z).
    \end{equation*}
\end{example}

\begin{example}[An extension of Blackwell's condition]\label{eg:blackwell}
    Let $D$ be a discount operator with $\rho(D) < 1$, and let $S$ be an order
    preserving self-map on $\bmX$ such that
    \begin{equation}\label{eq:blackwell}
        S(v + g) \leq S v + D g
        \qquad (v \in \bmX, \; g \in \bmX_+).
    \end{equation}
    Then $S$ is $D$-contracting on $\bmX$.  Indeed, if $v, w \in \bmX$ and $g
    \coloneqq |v - w|$, then $v \leq w + g$, so $S v \leq S(w + g) \leq S w + D
    g$, and reversing the roles of $v$ and $w$ gives $|S v - S w| \leq D g$.
    When $D g = \beta \|g\| \, \1$ for some $\beta \in [0, 1)$, monotonicity
    of $S$ shows that \eqref{eq:blackwell} is equivalent to Blackwell's
    sufficient condition $S(v + c \1) \leq S v + \beta c \1$ for $c \geq 0$,
    and we recover the classical fact that it implies sup-norm contractivity
    with respect to $\beta$.
\end{example}

\subsection{Fixed Point Results}\label{ss:fp}

Now we state some fixed-point results for $D$-contractions. In the next lemma,
$D$ is a discount operator with $\rho(D) < 1$, $\Msf$ is a subset of $\bmX$, and
$\setntn{S_\sigma}{\sigma \in \Sigma}$ is a family of self-maps on $\Msf$,
indexed by an arbitrary nonempty set $\Sigma$.

\begin{lemma}\label{l:dc}
    The following statements are true.
    \begin{enumerate}
        \item If $\Msf$ is closed and $S$ is a $D$-contracting self-map on $\Msf$, then $S$ is
            eventually sup-norm contracting, globally stable and converges
            geometrically on $\Msf$.
        \item If each $S_\sigma$ is $D$-contracting on $\Msf$, then
            the pointwise supremum $\hat S \coloneqq \sup_\sigma S_\sigma$ is
            $D$-contracting on any $V \subset \Msf$ such that $\hat S \colon V \to V$.
    \end{enumerate}
\end{lemma}

\begin{proof}
    Regarding (i), we first show that $|S^k v - S^k w| \leq \|v - w\| \, D^k
    \1$ for all $v, w \in \Msf$ and $k \geq 0$.  This holds for $k = 0$
    because $|v - w| \leq \|v - w\| \, \1$.  If it holds at $k$, then \eqref{eq:dc}, order preservation and
    positive homogeneity of $D$ give $|S^{k+1} v - S^{k+1} w| \leq D |S^k v -
    S^k w| \leq D(\|v - w\| \, D^k \1) = \|v - w\| \, D^{k+1} \1$.  Taking norms
    gives $\|S^k v - S^k w\| \leq \|D^k \1\| \, \|v - w\|$, so $S^n$ is sup-norm
    contracting with respect to $\|D^n \1\|$ whenever $\|D^n \1\| < 1$, which
    holds for some $n$ by \cref{l:rate}(iii).  Since $\Msf$ is a closed subset
    of the Banach space $\bmX$, it is complete, and a self-map on a complete
    metric space with a contracting iterate is globally stable \citep[see,
    e.g.,][]{goebel1990topics}.  Let $\bar u$ be
    the fixed point of $S$ in $\Msf$.  For $u \in \Msf$, the bound above and
    \cref{l:rate}(iv) then give, with $M$ and $\gamma$ as in that lemma, $\|S^k u - \bar u\| = \|S^k u - S^k \bar
    u\| \leq \|D^k \1\| \, \|u - \bar u\| \leq M \gamma^k \|u - \bar u\|$.

    Regarding (ii), let $V \subset \Msf$ satisfy $\hat S V \subset V$, and fix
    $v, w \in V$.  For each $\sigma$, $S_\sigma \, v \leq S_\sigma \, w + D|v -
    w| \leq \hat S w + D|v - w|$.  Taking the supremum over $\sigma$ gives
    $\hat S v - \hat S w \leq D|v - w|$, and reversing the roles of $v$ and $w$ completes the proof.
\end{proof}

\cref{l:dc}(i) is a variant of fixed point results in which the Lipschitz
constant is an operator rather than a scalar, going back to Kantorovich's
method of majorants, \cite{schroder1956iterationsverfahren} and
\cite{perov1964cauchy} \citep[see][]{zabrejko1997k,
krasnoselskii1972approximate}.  Two features are specific to dynamic
programming: $D$ acts on all bounded nonnegative functions, which avoids the
measurability problems created by suprema over uncountable sets of actions,
and, by part~(ii), $D$-contractivity with a common $D$ passes to pointwise
suprema, which is what allows the Bellman operator to be controlled.

\section{Abstract Theory}\label{s:dp}

This section develops the abstract theory. We first define abstract dynamic
programs, state the optimality properties we aim to establish, and list three
major algorithms.  We then introduce uniformly $D$-contracting programs,
state our main optimality and convergence results, and finish with a
discussion of the long-run discount condition $\rho(D) < 1$, including tools
for verifying it (\cref{ss:test}).  \cref{s:kernel}
specializes these results to linear decision processes.  Proofs are given in
\cref{s:app_proofs}.

\subsection{Abstract dynamic programs}\label{ss:dp}

Let $V$ be a nonempty closed subset of $\bmX$.  An \navy{abstract dynamic
program} (ADP) on $V$ is a pair $(V, \TT)$, where $\TT =
\setntn{T_\sigma}{\sigma \in \Sigma}$ is a family of order preserving
self-maps on $V$ indexed by a nonempty set $\Sigma$.  The set $V$ is called
the \navy{value space}, elements of $\Sigma$ are called \navy{policies}, and
each $T_\sigma$ is called a \navy{policy operator}.  The value $(T_\sigma \,
v)(x)$ is interpreted as lifetime value from $x$ when policy $\sigma$ is
followed in the current period and continuation values are given by $v$.

\begin{example}
    Consider an elementary cake eating problem with initial cake size $\bar x$.
    Let $\Xsf = [0, \bar x]$. A policy is a map $\sigma$ determining
    consumption in each period.   The set $\Sigma$ is all Borel measurable maps $\sigma
    \colon \Xsf \to \Xsf$ with $0 \leq \sigma(x) \leq x$.
    At current cake size $x$, the agent consumes
    $\sigma(x)$ and saves $x-\sigma(x)$.  Given a continuous utility function
    $u$ on $\Xsf$, discount
    factor $\beta$, and with
    continuation values provided by $v$, the policy operator associated with
    $\sigma \in \Sigma$ is $(T_\sigma \, v)(x) = u(\sigma(x)) + \beta
    v(x-\sigma(x))$.
\end{example}

The \navy{Bellman operator} $T$ of $(V, \TT)$ is defined by
\begin{equation}\label{eq:bellop}
    (T v)(x) \coloneqq \sup_{\sigma \in \Sigma} \; (T_\sigma \, v)(x)
    \qquad (v \in V, \; x \in \Xsf).
\end{equation}
In general, $Tv$ takes values in $(-\infty, \infty]$ and need not be Borel
measurable.\footnote{In \cite{sargent2025siam}, the supremum in
\eqref{eq:bellop} is taken in the partial order of $V$.  Since $V$ consists of
real-valued functions, we take it pointwise.  The two definitions agree
whenever the pointwise supremum lies in $V$.}  We say that $v \in V$ satisfies the
\navy{Bellman equation} if $Tv = v$.  Given $v \in V$, a policy $\sigma \in
\Sigma$ is called \navy{$v$-greedy} if
\begin{equation*}
    T_\tau \, v \leq T_\sigma \, v
    \quad \text{for all } \tau \in \Sigma,
\end{equation*}
in which case $T v = T_\sigma \, v$ and, in particular, $T v \in V$.  We let
$V_G$ denote the set of $v \in V$ for which at least one $v$-greedy policy
exists, and we call $(V, \TT)$ \navy{regular} if $V_G = V$.

\subsection{Optimality}\label{ss:opt}

The first step toward optimality is to assign a value
to each policy.
When $T_\sigma$ has a unique fixed point in $V$, this fixed point is
denoted by $v_\sigma$ and called the \navy{$\sigma$-value function}.  It
represents lifetime value under the policy $\sigma$.  The \navy{value
function} is (when every $v_\sigma$ is defined)
\begin{equation*}
    v^*(x) \coloneqq \sup_{\sigma \in \Sigma} v_\sigma(x)
    \qquad (x \in \Xsf).
\end{equation*}
A policy $\sigma \in \Sigma$ is called \navy{optimal} if $v_\sigma = v^*$.
We say that \navy{Bellman's principle of optimality holds} if
\begin{equation*}
    \sigma \in \Sigma \text{ is optimal }
    \iff
    \sigma \in \Sigma \text{ is $v^*$-greedy}.
\end{equation*}
Following \cite{sargent2025siam}, we say that the \navy{fundamental
optimality properties} hold for $(V, \TT)$ if
\begin{enumerate}
    \item[(B1)] at least one optimal policy exists,
    \item[(B2)] $v^*$ is the unique solution to the Bellman equation in $V$, and
    \item[(B3)] Bellman's principle of optimality holds.
\end{enumerate}

\subsection{Algorithms}\label{ss:alg}

We consider three algorithms.  \navy{Value function iteration} (VFI) computes
the sequence $(T^n v)_{n \geq 0}$ from an initial condition $v \in V$ for which
the iterates are well defined.
\navy{Howard policy iteration} (HPI) generates a
sequence of policies $(\sigma_k)_{k \geq 0}$ in $\Sigma$ such that
\begin{equation}\label{eq:hpi}
    \text{$\sigma_k$ is $v_{\sigma_{k-1}}$-greedy for all $k \geq 1$}.
\end{equation}
Given $m \in \NN$, \navy{optimistic policy iteration} (OPI) generates a sequence
$(v_k)_{k \geq 0}$ in $V$ and policies $(\sigma_k)_{k \geq 1}$ such that
\begin{equation}\label{eq:opi}
    \text{$\sigma_k$ is $v_{k-1}$-greedy and }
    v_k = T_{\sigma_k}^m v_{k-1}
    \quad \text{for all $k \geq 1$}.
\end{equation}
When $m = 1$, OPI reduces to VFI, and HPI can be viewed as the limiting case $m =
\infty$ \citep{bertsekas2022abstract}.  For HPI and OPI, the sequences in
\eqref{eq:hpi} and \eqref{eq:opi} exist only if the required greedy policies
exist, which is always the case when $(V, \TT)$ is regular.

\subsection{Main results}\label{ss:main}

Let $D$ be a discount operator.  We say that $(V, \TT)$ is \navy{uniformly
$D$-contracting} if every policy operator is $D$-contracting on $V$; that is, if
$\rho(D) < 1$ and
\begin{equation}\label{eq:oc}
    |T_\sigma \, v - T_\sigma \, w| \leq D |v - w|
    \quad \text{for all } \sigma \in \Sigma \text{ and } v, w \in V.
\end{equation}
The key feature of \eqref{eq:oc} is that every policy operator is
$D$-contracting for the same discount operator $D$.  By \cref{l:dc}(ii),
this allows the Bellman operator, and not just each policy operator, to be
controlled, as the next lemma shows.  Its proof is in \cref{s:app_proofs}.

\begin{lemma}\label{l:basic}
    Let $(V, \TT)$ be uniformly $D$-contracting and suppose that $V_G$ is
    nonempty.  Then $T v \in \bX$ for every $v \in V$, and $T$ is
    $D$-contracting on any $V' \subset V$ with $T(V') \subset V'$.
\end{lemma}

Our first main result establishes optimality without
requiring regularity of the ADP. Instead, we only require
the existence of a nonempty closed subset of the value
space on which greedy policies exist and which is
invariant under the Bellman operator.

\begin{theorem}[Optimality results]\label{t:adp}
    Let $(V, \TT)$ be uniformly $D$-contracting, and suppose that there exists
    a nonempty closed set $C \subset V_G$ with $T(C) \subset C$.  Then the
    following statements are true.
    \begin{enumerate}
        \item Each $T_\sigma$ has a unique fixed point $v_\sigma$ in $V$
            and converges geometrically on $V$.
        \item The fundamental optimality properties hold, and $v^* \in C$.
        \item $T$ is eventually sup-norm contracting on $C$ and converges
            geometrically on $C$, with fixed point $v^*$.
        \item If $(\sigma_k)$ is any HPI sequence, then $v_{\sigma_k} \to v^*$
            geometrically.
    \end{enumerate}
\end{theorem}

The set $C$ in \cref{t:adp} is a set of candidate value functions on which
greedy policies exist and which the Bellman operator preserves.  For dynamic
programs with continuous primitives, the natural choice is a space of
continuous functions (\cref{ss:gb}).  Part~(iv) requires nothing beyond the
existence of $C$: it applies to any HPI sequence that exists.  When $(V, \TT)$
is regular, we can take $C = V$, and stronger convergence results are
available.

\begin{theorem}[Algorithms]\label{t:adpreg}
    Let $(V, \TT)$ be regular and uniformly $D$-contracting.  Then $T$ is a
    self-map on $V$, all conclusions of \cref{t:adp} hold with $C = V$, and
    \begin{enumerate}
        \item For every initial policy, an HPI sequence exists and
            converges geometrically, and
        \item for every $m \in \NN$ and every $v_0 \in V$, an OPI sequence
            in \eqref{eq:opi} exists; if in addition $v_0 \leq T v_0$, then
            $v_k \uparrow v^*$ and the sequence converges geometrically.
    \end{enumerate}
\end{theorem}

\subsection{Discussion of the long-run discount condition}\label{ss:test}

This subsection interprets the condition $\rho(D) < 1$ and collects results
that help to verify it.  Throughout, $D$ is a discount operator.

In applications, $D g(x)$ is interpreted as the present value, conditional on
current state $x$, of a payoff $g \in \bX_+$ received next period, and $D^n
g(x)$ as the present value of $g$ received $n$ periods from now.  Order
preservation says that present value is increasing in the payoff.  Positive
homogeneity holds in all applications we are aware of.  These include standard
constant discounting, discounting that depends on an exogenous state, as in
\cite{toda2021perov} and \cite{stachurski2021dynamic}, and discounting of
market payoffs under the law of one price.  Positive homogeneity is also
implied by the sublinearity assumption that \cite{bloise2023dont} place on the
supergradient of the Bellman operator.

Let $\Delta_n \coloneqq \|D^n \1\|$, the largest present value, across current
states, of a unit payoff received $n$ periods from now.  We call $\Delta_n$ the
\navy{$n$-period discount bound} of $D$ and the sequence $(\Delta_n)_{n \geq 0}$
its \navy{discount profile}.  The next lemma is proved in
\cref{s:app_proofs}.

\begin{lemma}\label{l:rate}
    The following statements hold.
    \begin{enumerate}
        \item $\|D^k\| = \Delta_k$ for all $k \geq 0$.
        \item The limit defining $\rho(D)$ exists and $\rho(D) = \lim_k
            \Delta_k^{1/k} = \inf_k \Delta_k^{1/k}$.
        \item $\rho(D) < 1$ if and only if $\Delta_n < 1$ for some $n \in
            \NN$.
        \item If $\rho(D) < 1$, then there exist $M < \infty$ and
            $\gamma \in (0, 1)$ with $\Delta_k \leq M \gamma^k$ for all
            $k \geq 0$.
    \end{enumerate}
\end{lemma}

By \cref{l:rate}(iii), $\rho(D) < 1$ says exactly that the present value of a
unit payoff falls below one at some finite horizon.  When $D$ is a positive
linear operator on $\bX$, $D^n \1$ is the price of
an $n$-period zero-coupon bond, and $\rho(D) < 1$ is the
analogue of a positive long-run yield in the sense of \cite{hansen2009long}.

The next lemma, proved in \cref{s:app_proofs}, gives a useful
drift condition for $\rho(D) < 1$.

\begin{lemma}\label{l:drift}
    Let $D$ be a discount operator.  If there exist $w \in \bX_+$ and
    constants $c \geq 1$ and $\theta \in [0, 1)$ such that
    \begin{equation}\label{eq:drift}
        \1 \leq w \leq c \, \1
        \quad \text{and} \quad
        D w \leq \theta \, w,
    \end{equation}
    then $\|D^n \1\| \leq c \, \theta^n$ for all $n \in \NN$; in particular,
    $\rho(D) \leq \theta < 1$.  Conversely, if $D$ is subadditive and $\rho(D) <
    1$, then there exist $w \in \bX_+$, $c \geq 1$ and $\theta \in [0, 1)$ satisfying
    \eqref{eq:drift}.
\end{lemma}

The drift condition \eqref{eq:drift} also yields an equivalent
weighted supremum norm under which every map controlled
by $D$ is a contraction with modulus $\theta$.
Thus, when $D$ is subadditive, the long-run discount
condition is equivalent to the existence of such a
weight function.

\cref{s:kernel} gives further tests for $\rho(D) < 1$ when $D$ is built from a
family of kernels.

\section{The additively separable case}\label{s:kernel}

This section specializes the abstract theory to decision
processes with additively separable rewards. 
This setting allows us to derive a probabilistic characterization of long-run discounting
and optimality conditions from model primitives.
In particular,
discounting is explicit, and the discount factor can depend
on the current state, the current action and the next state.

\subsection{Transition kernels}\label{ss:kernels}

Let $\Usf$ be a separable metric space.  A \navy{transition kernel} (or simply
\navy{kernel}) from $\Usf$ to $\Xsf$ is a map $K$ from $\Usf$ times the Borel
sets of $\Xsf$ into $\RR_+$ such that $K(u, \cdot)$ is a measure for each $u \in
\Usf$, $u \mapsto K(u, E)$ is Borel measurable for each Borel set $E \subset
\Xsf$, and $\|K\| \coloneqq \sup_{u \in \Usf} K(u, \Xsf)$ is finite. We call $K$
\navy{stochastic} if $K(u, \Xsf) = 1$ for all $u \in \Usf$. When $\Usf = \Xsf$
we say that $K$ is a transition kernel on $\Xsf$.

If $K$ is a transition kernel from $\Usf$ to $\Xsf$, then
\begin{equation*}
    (Kh)(u) \coloneq \int h(x') K(u, \diff x')
    \qquad
    (u \in \Usf, \; h \in \bmX)
\end{equation*}
defines an operator from $\bmX$ to $bm\Usf$ and $\|K\|$ is its operator
norm. We call $K$ \navy{weak Feller} if $Kh \in bc\Usf$ whenever $h \in \bcX$,
and \navy{strong Feller} if $Kh \in bc\Usf$ whenever $h \in \bmX$.

\subsection{Definition and results}\label{ss:gb}

In what follows, a \navy{linear decision process} (LDP)
on $(\Xsf, \Asf)$ is a triple $(\Gamma, r, K)$
consisting of a nonempty correspondence $\Gamma$ from $\Xsf$ to $\Asf$, with
graph $\Gsf \coloneqq \setntn{(x, a) \in \Xsf \times \Asf}{a \in \Gamma(x)}$,
a bounded Borel function $r$ on $\Gsf$, and a kernel $K$ from $\Gsf$ to $\Xsf$.
We call $\Gamma$ the \navy{feasible correspondence}, $\Gsf$ the set of
\navy{feasible state-action pairs}, $r$ the \navy{reward function} and $K$ the
\navy{discount kernel}.  The Bellman equation is
\begin{equation}\label{eq:bellgb}
    v(x) = \sup_{a \in \Gamma(x)}
    \left\{ r(x, a) + \int v(x') \, K(x, a, \diff x') \right\}
    \qquad (x \in \Xsf).
\end{equation}
Often we focus on the case
\begin{equation}\label{eq:betap}
    K(x, a, \diff x') = \beta(x, a, x') \, P(x, a, \diff x'),
\end{equation}
where $P$ is a stochastic kernel from $\Gsf$ to $\Xsf$ and $\beta \colon \Gsf
\times \Xsf \to \RR_+$ is bounded and Borel measurable.  Here $\beta(x, a, x')$
is the discount factor applied to next period's value. The kernel $K$ therefore combines
discounting and transition probabilities. In the setting of
\eqref{eq:betap},  $K$ is weak Feller whenever $P$ is weak Feller and $\beta$ is
continuous.\footnote{Let $h \in \bcX$ and let $(x_n, a_n)
    \to (x, a)$ in $\Gsf$.  The functions $f_n(x') \coloneqq \beta(x_n, a_n, x')
    h(x')$ are uniformly bounded and converge continuously to $f(x') \coloneqq
    \beta(x, a, x') h(x')$, while $P(x_n, a_n, \cdot) \to P(x, a, \cdot)$
weakly.  Hence $\int f_n \diff P(x_n, a_n, \cdot) \to \int f \diff P(x, a,
\cdot)$ \citep[Theorem~5.5]{billingsley1968convergence}.}

A \navy{feasible policy} is a Borel measurable map $\sigma \colon \Xsf \to \Asf$
with $\sigma(x) \in \Gamma(x)$ for all $x \in \Xsf$.  The set of feasible
policies is denoted by $\Sigma$, and we assume throughout that it is
nonempty.\footnote{This holds under the conditions of \cref{t:main}; see
\cref{l:semireg,l:regular}.}  For $\sigma \in \Sigma$, let $r_\sigma(x)
\coloneqq r(x, \sigma(x))$ and $(K_\sigma h)(x) \coloneqq \int h(x') K(x,
\sigma(x), \diff x')$.  The policy operators
\begin{equation*}
    T_\sigma \, v = r_\sigma + K_\sigma v
    \qquad (v \in \bmX, \; \sigma \in \Sigma)
\end{equation*}
are order preserving self-maps on $\bmX$, so $\setntn{T_\sigma}{\sigma \in
\Sigma}$ is an ADP on $\bmX$, and all definitions of \cref{s:dp} apply to
$(\Gamma, r, K)$ through this ADP.  Since, for any $x \in \Xsf$ and $a \in
\Gamma(x)$, the policy obtained by resetting any $\sigma \in \Sigma$ to equal
$a$ at the single point $x$ is again feasible, the Bellman operator is given
by the right-hand side of \eqref{eq:bellgb}, and $\sigma$ is $v$-greedy if and
only if $\sigma(x)$ attains the supremum in \eqref{eq:bellgb} for all $x$.

The \navy{controlled discount operator} of $K$ is
\begin{equation}\label{eq:dk}
    (D g)(x)
    \coloneqq \sup_{a \in \Gamma(x)} \int g(x') \, K(x, a, \diff x')
    \qquad (g \in \bX_+, \; x \in \Xsf),
\end{equation}
where, when $g$ is not Borel measurable, the integral is an outer
integral. \footnote{For a finite measure $\mu$ on $\Xsf$ and $g \in \bX_+$, the
outer integral is $\int g \diff \mu \coloneqq \inf \setntn{\int h \diff
\mu}{h \in \bmX, \; h \geq g}$.  It agrees with the ordinary integral when $g$
is Borel measurable, and it is order preserving, positively homogeneous and
subadditive in $g$.}  By construction, $D$ controls all policy operators
simultaneously. The operator $D$ is order preserving, positively
homogeneous and subadditive, with $0 \leq D g \leq \|K\| \, \|g\| \, \1$.  We
say that $K$ satisfies the \navy{long-run discount condition} if $\rho(D) < 1$
for its controlled discount operator $D$.
In this case, the LDP is
uniformly $D$-contracting, since
\begin{equation*}
    |T_\sigma \, v - T_\sigma \, w|
    = |K_\sigma (v - w)|
    \leq K_\sigma |v - w|
    \leq D |v - w|
    \qquad (v, w \in \bmX, \; \sigma \in \Sigma).
\end{equation*}
Moreover, $K_\sigma^t \1 \leq D^t \1$, so $\|K_\sigma^t\| \leq \Delta_t \leq M
\gamma^t$ by \cref{l:rate}(iv), and the $\sigma$-value functions are
\begin{equation}\label{eq:neumann}
    v_\sigma = \sum_{t=0}^\infty K_\sigma^t \, r_\sigma
    = (I - K_\sigma)^{-1} r_\sigma,
\end{equation}
the expected discounted sums of rewards under $\sigma$.  This also makes the
policy evaluation step in HPI explicit.

\begin{theorem}[Linear decision processes]\label{t:main}
    Let $(\Gamma, r, K)$ be an LDP whose discount kernel $K$
    satisfies the long-run discount condition.
    \begin{enumerate}
        \item[(a)] If $\Gamma$ is nonempty, compact-valued and continuous, $r$
            is continuous on $\Gsf$ and $K$ is weak Feller, then all
            conclusions of \cref{t:adp} hold with $V = \bmX$ and $C = \bcX$.
            In particular, the fundamental optimality properties hold, $v^* \in
            \bcX$, and VFI converges geometrically from any $v \in \bcX$.
        \item[(b)] If either $\Asf$ is finite and $\Gsf$ is Borel, or $\Gamma$
            is nonempty, compact-valued and continuous, $r$ is continuous on
            $\Gsf$ and $K$ is strong Feller, then the ADP is regular, and all
            conclusions of \cref{t:adpreg} hold with $V = \bmX$.
    \end{enumerate}
\end{theorem}

\begin{proof}
    The LDP is uniformly $D$-contracting by the discussion above.
    Under the conditions of (a), $(x, a) \mapsto r(x, a) + \int v \diff K(x, a,
    \cdot)$ is continuous on $\Gsf$ for every $v \in \bcX$, so \cref{l:semireg}
    shows that $C = \bcX$ satisfies the conditions of \cref{t:adp}.  Under
    the conditions of (b), the ADP is regular by \cref{l:regular}, and
    \cref{t:adpreg} applies.
\end{proof}

\begin{example}[Markov decision processes]\label{eg:mdp}
    If $\beta \in [0, 1)$ is constant, then \eqref{eq:betap} yields a standard
    Markov decision process \citep{puterman2005markov}.
    In this case $(D g)(x) = \beta \sup_{a \in \Gamma(x)} \int g \diff P(x, a,
    \cdot)$ and $D^n \1 = \beta^n \1$, so the long-run discount condition
    holds with $n = 1$, and \cref{t:main} recovers the classical results.  The
    formulation of \citet[Ch.~9]{stokey1989recursive}, in which the agent
    chooses next period's endogenous state, can also be handled via this framework.
\end{example}

\subsection{When does the long-run discount condition hold?}\label{ss:compute}

Under weak Feller conditions, the iterates of $D$ admit a useful
representation in terms of the policy operators $K_\sigma$, which leads to a
probabilistic interpretation of the long-run discount condition.

\begin{proposition}\label{p:dkcomp}
    Let $\Gamma$ be nonempty, compact-valued and continuous, and let $K$ be
    weak Feller.  Then, for all $n \in \NN$,
    \begin{equation}\label{eq:jointrep}
        D^n \1
        = \max_{(\sigma_1, \ldots, \sigma_n) \in \Sigma^n}
        K_{\sigma_1} K_{\sigma_2} \cdots K_{\sigma_n} \1,
    \end{equation}
    where the maximum is pointwise and is attained by a single tuple
    $(\sigma_1, \ldots, \sigma_n)$ at every $x \in \Xsf$.  In particular,
    $\Delta_n = \max_{(\sigma_1, \ldots, \sigma_n) \in \Sigma^n} \| K_{\sigma_1}
    \cdots K_{\sigma_n} \1 \|$.
\end{proposition}

\begin{proof}
    By \cref{l:dkmeas}(a), $g_k \coloneqq D^k \1$ lies in $\bcX_+$ for
    all $k$.  By the definition of $D$, we have $K_\sigma g \leq D g$ for
    all $\sigma \in \Sigma$ and $g \in \bmX_+$.  Since $D$ is order
    preserving, induction gives $K_{\sigma_1} \cdots K_{\sigma_n} \1 \leq
    D^n \1$ for all $(\sigma_1, \ldots, \sigma_n)$.  For the reverse
    inequality, fix $k \geq 1$.  Applying the measurable maximum theorem to
    $f(x, a) = \int g_{k-1} \diff K(x, a, \cdot)$, as in the proof of
    \cref{l:semireg}, yields $\tau_k \in \Sigma$ with $g_k = D g_{k-1} =
    K_{\tau_k} g_{k-1}$.  Hence
    \begin{equation*}
        D^n \1
        = K_{\tau_n} g_{n-1}
        = K_{\tau_n} K_{\tau_{n-1}} g_{n-2}
        = \cdots
        = K_{\tau_n} K_{\tau_{n-1}} \cdots K_{\tau_1} \1,
    \end{equation*}
    so the maximum in \eqref{eq:jointrep} is attained at $(\sigma_1, \ldots,
    \sigma_n) = (\tau_n, \ldots, \tau_1)$.
\end{proof}

In the leading case \eqref{eq:betap}, this representation has a simple
probabilistic interpretation.  For $\pi = (\sigma_1, \ldots, \sigma_n) \in
\Sigma^n$ and $x \in \Xsf$, let $(X_t)$ be the Markov chain started at $x$ in
which the action $A_t = \sigma_{t+1}(X_t)$ is taken at time $t$ and $X_{t+1}$
is drawn from $P(X_t, A_t, \cdot)$, and let $\EE_x^\pi$ denote expectation
with respect to its law.  By induction and the Markov property, $(K_{\sigma_1}
\cdots K_{\sigma_n} \1)(x) = \EE_x^\pi \prod_{t=0}^{n-1} \beta(X_t, A_t,
X_{t+1})$, so, under the conditions of \cref{p:dkcomp},
\begin{equation}\label{eq:dn}
    \Delta_n
    = \sup_{x \in \Xsf} \, \sup_{\pi \in \Sigma^n}
    \EE_x^\pi \prod_{t=0}^{n-1} \beta(X_t, A_t, X_{t+1}).
\end{equation}
Thus the long-run discount condition requires the largest expected cumulative
discount factor over some finite horizon to be strictly less than one,
uniformly over initial states, even though individual discount factors
$\beta(x, a, x')$ may exceed one.

\section{Special Cases and Extensions}\label{s:special}

This section shows how several existing frameworks fit within our theory and
what our results add in each case.  We first specialize to finite models
(\cref{ss:finite}), where the long-run discount condition is equivalent to
stability of every stationary policy.  Stochastic shortest path problems
(\cref{ss:ssp}) are LDPs with action-dependent discounting.
Q-factor and expected value formulations (\cref{ss:qfactor}) are abstract
dynamic programs but not LDPs.  \cref{ss:sz,ss:perov} treat exogenous
state-dependent discounting, as in \cite{stachurski2021dynamic} and
\cite{toda2021perov}, and \cref{ss:weighted} extends the results to unbounded
rewards.

\subsection{Finite models}\label{ss:finite}

We now specialize to a finite LDP $(\Gamma, r, K)$.
Suppose that $\Xsf$ and $\Asf$ are finite and endowed with the discrete
topology.  In this setting, any nonempty feasible correspondence $\Gamma$ is
compact-valued and continuous, any kernel $K$ is automatically weak Feller, and
the operator $K_\sigma$ is a nonnegative matrix
for each policy $\sigma \in \Sigma$. 
Let $\kK \coloneqq \setntn{K_\sigma}{\sigma \in \Sigma}$ and let
\begin{equation*}
    \hat \rho(\kK)
    \coloneqq \lim_{n \to \infty}
    \max_{(\sigma_1, \ldots, \sigma_n) \in \Sigma^n}
    \| K_{\sigma_1} \cdots K_{\sigma_n} \|^{1/n}
\end{equation*}
be the joint spectral radius of $\kK$, where $\|\cdot\|$ is the operator norm
induced by the supremum norm.  Let $\rho(M)$ denote the spectral radius of a
square matrix $M$.

The following result characterizes the long-run discount condition in terms of
the joint spectral radius of the family of policy operators, and equivalently
in terms of the spectral radius of each individual policy operator.

\begin{proposition}\label{p:finite}
    If $\Xsf$ and $\Asf$ are finite, then the following statements are
    equivalent:
    \begin{enumerate}
        \item $K$ satisfies the long-run discount condition.
        \item $\hat \rho(\kK) < 1$.
        \item $\rho(K_\sigma) < 1$ for every $\sigma \in \Sigma$.
    \end{enumerate}
\end{proposition}

\begin{proof}
    Since each product $M = K_{\sigma_1} \cdots K_{\sigma_n}$ is a nonnegative
    matrix, $\|M\| = \|M \1\|$.  Hence, by \cref{p:dkcomp},
    $\Delta_n = \max_{(\sigma_1, \ldots, \sigma_n)} \|K_{\sigma_1} \cdots
    K_{\sigma_n}\|$, and so $\hat \rho(\kK) = \lim_n \Delta_n^{1/n} =
    \rho(D)$, which proves (i) $\iff$ (ii).

    (ii) $\Rightarrow$ (iii).  For each $\sigma$, Gelfand's formula gives
    $\rho(K_\sigma) = \lim_n \|K_\sigma^n\|^{1/n} \leq \hat \rho(\kK) < 1$.

    (iii) $\Rightarrow$ (i).  For each $\sigma \in \Sigma$, define the operator
    $S_\sigma$ on $\RR^\Xsf$ via $S_\sigma u \coloneqq \1 + K_\sigma u$.
    Since $\rho(K_\sigma) < 1$, $S_\sigma$ is globally stable with fixed point
    $u_\sigma = \sum_{t\geq 0}K_\sigma^t \1 \geq \1$, and hence order stable
    by \cref{l:stab}.  Moreover, for each $u \in \RR^\Xsf$, a policy
    $\sigma$ with $S_\tau u \leq S_\sigma u$ for all $\tau \in \Sigma$ can be
    chosen state by state.  Let $u^* \coloneqq \max_{\sigma\in\Sigma} u_\sigma$.
    By Theorem~5.4 of \cite{sargent2025siam}, $u^*$ satisfies
    $u^* = \max_{\sigma\in\Sigma} S_\sigma u^*$.
    Since maximizing rows can be chosen state by
    state, $\max_\sigma K_\sigma u^* = D u^*$, and therefore $D u^* = u^* -
    \1$.  With $c \coloneqq \|u^*\| \geq 1$, we have $\1 \leq u^* \leq c \, \1$ and
        $D u^* = u^* - \1 \leq u^* - \frac{u^*}{c} = (1 - 1/c) u^*$.
    \cref{l:drift} now gives
    $\Delta_n \leq c \, (1 - 1/c)^n$ for all $n$, so (i) holds.
\end{proof}

When rewards are positive, the long-run discount condition is also necessary and
sufficient for lifetime values to be finite.  To state this result, let
\begin{equation*}
    \bar v_\sigma(x) \coloneqq \sum_{t=0}^\infty (K_\sigma^t \, r_\sigma)(x)
    \in [0, \infty]
    \qquad (x \in \Xsf, \; \sigma \in \Sigma)
\end{equation*}
be the lifetime value of $\sigma$ when $r \geq 0$.  Under the long-run discount
condition, $\bar v_\sigma$ equals the $\sigma$-value function $v_\sigma$ in
\eqref{eq:neumann}.

\begin{corollary}\label{c:finite}
    If $r$ is positive on $\Gsf$, then $K$ satisfies the long-run discount
    condition if and only if $\max_{\sigma \in \Sigma} \bar v_\sigma(x) < \infty$
    for every $x \in \Xsf$.
\end{corollary}

\begin{proof}
    If the long-run discount condition holds, then each $\bar v_\sigma$ is finite
    by \eqref{eq:neumann}, and $\Sigma$ is finite.  Suppose instead that the
    condition fails.  By \cref{p:finite}, there is a $\sigma \in \Sigma$ with
    $\rho(K_\sigma) \geq 1$, so $\|K_\sigma^t \1\| = \|K_\sigma^t\| \geq
    \rho(K_\sigma)^t \geq 1$ for all $t$.  Let $m \coloneqq \min_{(x, a) \in
    \Gsf} r(x, a) > 0$.  Since $r_\sigma \geq m \1$ and $K_\sigma$ is
    nonnegative,
    \begin{equation*}
        \sum_{x \in \Xsf} \bar v_\sigma(x)
        \geq m \sum_{t=0}^\infty \sum_{x \in \Xsf} (K_\sigma^t \1)(x)
        \geq m \sum_{t=0}^\infty \|K_\sigma^t \1\|
        = \infty.
    \end{equation*}
    As $\Xsf$ is finite, $\bar v_\sigma(x) = \infty$ for some $x \in \Xsf$.
\end{proof}

\subsection{Stochastic shortest paths}\label{ss:ssp}

Stochastic shortest path problems minimize the expected total cost incurred
before reaching an absorbing terminal state $\partial$
\citep[see, e.g.,][]{bertsekas1991analysis, bertsekas2022abstract}.
Termination is exogenous, but its probability depends on the action, so the
problem has action-dependent discounting.

Let $\Asf, \Xsf$ be finite, where $\Xsf$ is a set of non-terminal states, and
let the next state be drawn from $P(x, a, \cdot)$, where $P$ is a stochastic
kernel from $\Gsf$ to $\Xsf \cup \{\partial\}$.  Normalize the terminal payoff
to zero, and let $r$, the negative of the stage cost, be bounded and Borel
measurable on $\Gsf$.  With $K(x, a, E) \coloneqq P(x, a, E)$ for Borel sets $E
\subset \Xsf$, the Bellman equation is \eqref{eq:bellgb}, so the problem is the
LDP $(\Gamma, r, K)$. Its one-period discount factor is the survival probability
$K(x, a, \Xsf) = 1 - P(x, a, \{\partial\})$.  If $\tau$ is the first time the
process reaches $\partial$, the Markov property gives $(K_{\sigma_1} \cdots
K_{\sigma_n} \1)(x) = \mathbb{P}_x^\pi(\tau > n)$ for $\pi = (\sigma_1, \ldots,
\sigma_n)$, so, by \cref{p:dkcomp}, $(D^n \1)(x) =
\max_{\pi \in \Sigma^n} \mathbb{P}_x^\pi(\tau > n)$.  The long-run discount
condition therefore requires that, for some horizon $n$, the probability of
termination within $n$ periods be bounded away from zero, uniformly over initial
states and $n$-period Markov policies. A stationary policy $\sigma$ is called
\navy{proper} if $\partial$ is reached almost surely from every initial state.

\begin{proposition}\label{p:ssp}
    For the finite stochastic shortest path problem, the long-run discount condition holds
    if and only if every stationary policy is proper.  In this case, all
    conclusions of \cref{t:main}~\textup{(b)} hold.
\end{proposition}

\begin{proof}
    Here $K_\sigma$ is a nonnegative matrix with $(K_\sigma^n \1)(x) =
    \mathbb{P}_x^\sigma(\tau > n)$.  Since $\|K_\sigma^n\| = \|K_\sigma^n
    \1\|$, \cref{p:finite} shows that the long-run discount condition holds if
    and only if $\|K_\sigma^n \1\| \to 0$ for every $\sigma$, which, since
    $\Xsf$ is finite, is the statement that $\mathbb{P}_x^\sigma(\tau = \infty)
    = 0$ for every $x$ and $\sigma$.  The conclusions follow from
    \cref{t:main}~\textup{(b)}, since $\Asf$ is finite and $\Gsf$ is finite and hence
    Borel.
\end{proof}

%

\subsection{Q-factors and expected value functions}\label{ss:qfactor}

Some Bellman equations of practical importance place the maximization inside the
expectation.  Leading examples are the Q-factor equations used in reinforcement
learning \citep{watkins1989learning} and the expected value equations used in
structural estimation \citep{rust1987optimal}.  While these representations are
not LDPs, we show that both can be treated under the same LDP discount condition
in \cref{s:kernel}. 

We begin with an LDP $(\Gamma, r, K)$, with state and action spaces $\Xsf$ and
$\Asf$. To simplify the exposition, we assume these spaces are finite. Let
$\RR^\Gsf$ be the set of all real-valued functions on $\Gsf$. We consider two
variations on the standard Bellman equation.

\subsubsection{Q-factors}\label{sss:qfs}  

For $q \in \RR^\Gsf$ and $\sigma \in \Sigma$, we define
the policy operator
\begin{equation*}
    (S_\sigma \, q)(x, a)
    \coloneqq r(x, a) + \sum_{x'} q(x', \sigma(x')) \, K(x, a, x').
\end{equation*}
If $\sigma(x) \in \argmax_{a \in \Gamma(x)} q(x, a)$ for all $x$, then
$S_\tau \, q \leq S_\sigma \, q$ for all $\tau$, so the ADP is regular, with
Bellman equation
\begin{equation}\label{eq:qbell}
    q(x, a)
    = r(x, a) + \sum_{x'} \max_{a' \in \Gamma(x')} q(x', a') \, K(x, a, x').
\end{equation}
This is the well-known Q-factor Bellman equation from
Q-learning \citep{watkins1989learning}.

\subsubsection{Expected value functions}\label{sss:evfs}

In the discrete choice models of
\cite{rust1987optimal}, the agent also observes a payoff shock $e$, drawn {\sc
iid} from a distribution $\nu$ on a measurable space $\Esf$.  Here we replace
the reward function of the LDP with $r(x, a, e)$, which is assumed to be
measurable in $e$ with $\int \max_{a \in \Gamma(x)} |r(x, a, e)| \,
\nu(\diff e) < \infty$ for each $x$, which allows for unbounded shocks such as
the extreme value shocks that yield logit choice probabilities.  Policies can
now depend on $e$: they are measurable maps $\sigma \colon \Xsf \times \Esf \to \Asf$ with $\sigma(x, e) \in
\Gamma(x)$, and the policy operators are
\begin{equation*}
    (S_\sigma \, g)(x, a)
    \coloneqq \sum_{x'} \int
    \left\{ r(x', \sigma(x', e'), e') + g(x', \sigma(x', e')) \right\}
    \nu(\diff e') \, K(x, a, x').
\end{equation*}
If $\sigma(x, e) \in \argmax_{a \in \Gamma(x)} \{ r(x, a, e) + g(x, a) \}$,
with ties broken by a fixed ordering of $\Asf$, then $\sigma$ is measurable and
$S_\tau \, g \leq S_\sigma \, g$ for all $\tau$, so the ADP is regular, with
Bellman equation
\begin{equation}\label{eq:rust}
    g(x, a)
    = \sum_{x'} \int \max_{a' \in \Gamma(x')}
    \left\{ r(x', a', e') + g(x', a') \right\} \nu(\diff e') \, K(x, a, x').
\end{equation}

\subsubsection{Results}

The sets of policy operators in \cref{sss:qfs,sss:evfs} produce two ADPs,
both with value space $V = \RR^{\Gsf}$.
To treat them, we define 
\begin{equation*}
    (D_Q \, g)(x, a)
    \coloneqq \sum_{x'} \max_{a' \in \Gamma(x')} g(x', a') \, K(x, a, x')
    \qquad (g \in \RR^\Gsf_+).
\end{equation*}
We note that $D_Q$ has the same discount profile as the
controlled discount operator $D$ from \eqref{eq:dk}.  Indeed, if $(M
g)(x) \coloneqq \max_{a \in \Gamma(x)} g(x, a)$ and $(N h)(x, a) \coloneqq
\sum_{x'} h(x') K(x, a, x')$, then $D = M N$ and $D_Q = N M$, so $D_Q^n \1 = N
D^{n-1} \1$.  Since $\|M g\| = \|g\|$ for $g \geq 0$, this gives $\|D_Q^n
\1\| = \|M N D^{n-1} \1\| = \|D^n \1\| = \Delta_n$.

\begin{proposition}\label{p:qfactor}
    If $\Delta_n < 1$ for some $n \in \NN$, then the Q-factor and expected
    value ADPs are regular and uniformly $D_Q$-contracting, and all
    conclusions of \cref{t:adpreg} hold. 
\end{proposition}

\begin{proof}
    Regularity was shown above, and $\rho(D_Q) < 1$
    since $\|D_Q^n \1\| = \Delta_n$.  For the Q-factor ADP,
    \begin{equation*}
        |S_\sigma \, q - S_\sigma \, q'|(x, a)
        \leq \sum_{x'} |q - q'|(x', \sigma(x')) \, K(x, a, x')
        \leq (D_Q |q - q'|)(x, a),
    \end{equation*}
    and the same bound holds for the expected value ADP, with $\sigma(x')$
    replaced by $\sigma(x', e')$ and an additional integral over $e'$.  The
    claims now follow from \cref{t:adpreg}.
\end{proof}

When $K$ has the form of \eqref{eq:betap}, we can calculate $\Delta_n$ using
\eqref{eq:dn}.  In this setting, \cref{p:qfactor} allows us to treat Q-learning
and structural estimation via a natural long-run discounting condition.

\subsection{Exogenous state-dependent discounting}\label{ss:sz}

We show that the bounded framework of \cite{stachurski2021dynamic} is a special
case of \cref{t:main}; see \cref{s:intro} for how our results extend theirs.
Let $\Ysf$ and $\Zsf$ be separable metric spaces and let $\Xsf \coloneqq \Ysf
\times \Zsf$, where $y \in \Ysf$ is an endogenous state and $z \in \Zsf$ is an
exogenous state.  The agent chooses next period's endogenous state, so $\Asf =
\Ysf$ and $\Gamma$ maps $\Xsf$ into nonempty subsets of $\Ysf$.  The exogenous
state evolves according to a stochastic kernel $Q$ on $\Zsf$, and the discount
factor between $z$ and next period's state $z'$ is $\beta(z, z')$, where $\beta
\colon \Zsf \times \Zsf \to \RR_+$ is bounded and Borel measurable.  With a
bounded Borel reward $F$ on $\Gsf$, the Bellman equation
\begin{equation*}
    v(y, z) = \sup_{y' \in \Gamma(y, z)}
    \left\{
        F(y, z, y') + \int \beta(z, z') \, v(y', z') \, Q(z, \diff z')
    \right\}
\end{equation*}
is that of the LDP with reward $F$ and discount kernel $K((y, z), y', E)
\coloneqq \int \1\{(y', z') \in E\} \, \beta(z, z') \, Q(z, \diff z')$, whose
controlled discount operator is
\begin{equation*}
    (D g)(y, z)
    = \sup_{y' \in \Gamma(y, z)}
        \int \beta(z, z') \, g(y', z') \, Q(z, \diff z').
\end{equation*}
If $g(y, z) = h(z)$, then $(D g)(y, z) = (L_\beta \, h)(z) \coloneqq \int
\beta(z, z') \, h(z') \, Q(z, \diff z')$, since $\Gamma(y, z)$ is nonempty.
Hence, by the Markov property,
\begin{equation*}
    \Delta_n = \|L_\beta^n \1\| = r^\beta_n
    \coloneqq \sup_{z \in \Zsf} \EE_z \prod_{t=0}^{n-1} \beta(Z_t, Z_{t+1}),
\end{equation*}
where $(Z_t)$ is $Q$-Markov and $\EE_z$ conditions on $Z_0 = z$.  Following
\cite{stachurski2021dynamic}, $(\beta, Q)$ is \navy{eventually discounting} if
$r^\beta_n < 1$ for some $n$.  Eventual discounting is therefore exactly the
long-run discount condition for $K$, or equivalently $\rho(L_\beta) <
1$.\footnote{The case $\beta(z, z') = \beta(z)$ is the timing used in the main
results in \cite{stachurski2021dynamic}, in which the discount factor applied
to next period's value is known in the current period; $\beta(z, z') =
\beta(z')$ is their alternative timing, for which their eventual discounting
condition is equivalent to ours.}

\begin{proposition}\label{t:sz}
    Let $(\beta, Q)$ be eventually discounting.  If $\Gamma$ is compact-valued
    and continuous, $F$ is continuous, and $(y', z) \mapsto \int \beta(z, z')
    \, h(y', z') \, Q(z, \diff z')$ is continuous for each $h \in \bcX$, then
    all conclusions of \cref{t:main}~\textup{(a)} hold.
\end{proposition}

\begin{proof}
    $K$ is a kernel from $\Gsf$ to $\Xsf$ with $\|K\| \leq \|\beta\|$
    (measurability follows from a monotone class argument).  It satisfies the
    long-run discount condition by the discussion above, and is weak Feller
    under the stated continuity conditions.  Now apply \cref{t:main}~\textup{(a)}.
\end{proof}

\begin{remark}[General aggregators]\label{r:szgen}
    \cite{stachurski2021dynamic} also allow nonlinear aggregators, with Bellman
    equation $v(y, z) = \sup_{y' \in \Gamma(y, z)} B(y, z, y', v)$ and
    $|B(y, z, y', v) - B(y, z, y', w)| \leq \int \beta(z, z') \, |v(y', z') -
    w(y', z')| \, Q(z, \diff z')$.  These are not LDPs, but by this bound
    their policy operators $(T_\sigma v)(y, z) = B(y, z, \sigma(y, z), v)$ form
    an ADP that is uniformly $D$-contracting for the $D$ above.  If $B$ is an
    aggregator in the sense of \cref{s:app_proofs}, $\Gamma$ is compact-valued
    and continuous, and $B(\cdot, v)$ is continuous on $\Gsf$ for each $v \in
    \bcX$, then \cref{l:semireg} and \cref{t:adp} yield the conclusions of
    \cref{t:main}~\textup{(a)}.
\end{remark}

\subsection{Perov contractions}\label{ss:perov}

\cite{toda2021perov} uses Perov contractions (\cref{eg:perov}) to study
dynamic programs with bounded rewards and discounting driven by a finite
exogenous state.  The setting is that of \cref{ss:sz} with $\Zsf$ finite, with
the discrete metric, and $Q$ given by a stochastic matrix $p$, except that the
agent chooses an action $a \in \Gamma(y, z)$ from a separable metric space
$\Asf$, receives the bounded reward $u(y, z, a)$, and next period's endogenous
state is $g(y, z, a, z')$, where $u$ and $g$ are Borel measurable.  With $\Lambda(z, z') \coloneqq p(z, z') \, \beta(z,
z')$, the Bellman equation is
\begin{equation*}
    v(y, z) = \sup_{a \in \Gamma(y, z)}
    \left\{
        u(y, z, a)
        + \sum_{z' \in \Zsf} \Lambda(z, z') \, v(g(y, z, a, z'), z')
    \right\}.
\end{equation*}
This is the Bellman equation of the LDP with reward $u$ and kernel
$K((y, z), a, E) \coloneqq \sum_{z'} \Lambda(z, z') \, \1\{(g(y, z, a, z'),
z') \in E\}$.  As in \cref{ss:sz}, the controlled discount operator acts on
nonnegative functions of $z$ alone as $L_\beta$, which here is the Perov
coefficient matrix $\Lambda$.  Hence $\Delta_n = \|\Lambda^n\|$ in the maximum
row sum norm, and, by Gelfand's formula, $K$ satisfies the long-run discount condition if and only
if $\rho(\Lambda) < 1$, which is the condition imposed in Theorem~4 of
\cite{toda2021perov}.

\begin{proposition}\label{p:perov}
    In the setting above, suppose that $\rho(\Lambda) < 1$.  If $\Gamma$ is
    compact-valued and continuous, $u$ is continuous on $\Gsf$, and $(y, a)
    \mapsto g(y, z, a, z')$ is continuous for each $z, z' \in \Zsf$, then all
    conclusions of \cref{t:main}~\textup{(a)} hold.  If $\Asf$ is finite and $\Gsf$
    is Borel, then all conclusions of \cref{t:main}~\textup{(b)} hold.
\end{proposition}

\begin{proof}
    By the discussion above, $K$ satisfies the long-run discount condition.
    Under the continuity conditions, if $h \in \bcX$, then $((y, z), a)
    \mapsto \sum_{z'} \Lambda(z, z') \, h(g(y, z, a, z'), z')$ is continuous on
    $\Gsf$, since $\Zsf$ is discrete.  Hence $K$ is weak Feller, and the
    first claim follows from \cref{t:main}~\textup{(a)}.  The second claim follows from
    \cref{t:main}~\textup{(b)}.
\end{proof}

Relative to \cite{toda2021perov}, \cref{p:perov} adds the existence of optimal
policies, Bellman's principle of optimality, and geometric convergence of VFI,
HPI and OPI.  On the other hand, \cite{toda2021perov} works with arbitrary sets
and all bounded functions, without measurability requirements.

\subsection{Unbounded rewards}\label{ss:weighted}

So far, rewards have been bounded.  In many economic models, rewards grow
with a scale variable such as capital or wealth.  A standard approach
is to measure values relative to a weight function \citep{boyd1990recursive,
hernandez2012further, bertsekas2022abstract}.  Our results extend to this
setting because a change of units maps a weighted problem into a bounded one.

Let $\kappa \colon \Xsf \to (0, \infty)$ be Borel measurable, let $b_\kappa
\Xsf$ be the set of functions $f \colon \Xsf \to \RR$ with $f / \kappa \in
\bX$, paired with the norm $\|f\|_\kappa \coloneqq \|f / \kappa\|$ and the
pointwise order, and let $b_\kappa m \Xsf$ and $b_\kappa c \Xsf$ be its Borel
measurable and continuous elements.  The map $f \mapsto f / \kappa$ is an
isometric bijection from $b_\kappa \Xsf$ onto $\bX$ that preserves order,
absolute values and pointwise suprema.  It maps $b_\kappa m \Xsf$ onto
$\bmX$, and, when $\kappa$ is continuous, $b_\kappa c \Xsf$ onto $\bcX$.  It
therefore carries policy operators, discount operators, fixed points and
greedy policies of a problem on $b_\kappa m \Xsf$ to those of a problem on
$\bmX$, so all of our results transfer, with $\|\cdot\|_\kappa$ and $\kappa$
in place of $\|\cdot\|$ and $\1$.\footnote{In the language of Banach
lattices, $b_\kappa \Xsf$ is an AM-space with order unit $\kappa$.}

For LDPs, the transformed problem has a simple form.  Let
$(\Gamma, r, K)$ be as in \cref{s:kernel}, except that $r$ is only
required to be Borel measurable with $|r(x, a)| \leq c \, \kappa(x)$ on $\Gsf$
for some constant $c$, and suppose that
\begin{equation}\label{eq:kappa}
    \sup_{(x, a) \in \Gsf} \frac{1}{\kappa(x)} \int \kappa(x') \, K(x, a, \diff x') < \infty.
\end{equation}
Then $\hat K(x, a, \diff x') \coloneqq \kappa(x') K(x, a, \diff x') /
\kappa(x)$ is a kernel from $\Gsf$ to $\Xsf$, and dividing the Bellman equation
by $\kappa$ yields the LDP $(\Gamma, r / \kappa, \hat K)$, which
has a bounded reward.  In the leading case \eqref{eq:betap}, $\hat K$ has the
same form, with $P$ unchanged and $\beta(x, a, x')$ replaced by $\beta(x, a,
x') \kappa(x') / \kappa(x)$.  The
controlled discount operator of $\hat K$ is $h \mapsto D(\kappa h)/\kappa$,
where $D$ is given by \eqref{eq:dk} and extended to the nonnegative elements of
$b_\kappa X$, so the long-run discount condition for
$\hat K$ is the \navy{weighted long-run discount condition}
\begin{equation}\label{eq:wlrd}
    \|D^n \kappa\|_\kappa
    = \sup_{x \in \Xsf} \frac{(D^n \kappa)(x)}{\kappa(x)} < 1
    \quad \text{for some } n \in \NN.
\end{equation}

\begin{proposition}\label{p:weighted}
    Let $(\Gamma, r, K)$ be as above, and suppose that
    \eqref{eq:kappa} and \eqref{eq:wlrd} hold.
    \begin{enumerate}
        \item If $\Asf$ is finite and $\Gsf$ is Borel, then all conclusions of
            \cref{t:main}~\textup{(b)} hold with $\bmX$ and $\|\cdot\|$ replaced by $b_\kappa
            m \Xsf$ and $\|\cdot\|_\kappa$.
        \item If $\Gamma$ is nonempty, compact-valued and continuous, $\kappa$
            and $r$ are continuous, and $(x, a) \mapsto \int f \diff K(x, a,
            \cdot)$ is continuous on $\Gsf$ for every continuous $f \in
            b_\kappa \Xsf$, then all conclusions of \cref{t:main}~\textup{(a)} hold with
            $\bmX$, $\bcX$ and $\|\cdot\|$ replaced by $b_\kappa m \Xsf$,
            $b_\kappa c \Xsf$ and $\|\cdot\|_\kappa$.
    \end{enumerate}
\end{proposition}

\begin{proof}
    By the discussion above, $\hat K$ satisfies the long-run discount
    condition.  Under (i), \cref{t:main}~\textup{(b)} applies to $(\Gamma, r / \kappa,
    \hat K)$.  Under (ii), if $h \in
    \bcX$, then $\kappa h$ is a continuous element of $b_\kappa \Xsf$, so $(x,
    a) \mapsto \int h \diff \hat K(x, a, \cdot) = \int \kappa h \diff K(x, a,
    \cdot) / \kappa(x)$ is continuous on $\Gsf$.  Since $r / \kappa$ is also
    continuous, \cref{t:main}~\textup{(a)} applies to $(\Gamma, r / \kappa, \hat K)$.
    In both cases, multiplying by $\kappa$ transfers the conclusions back to
    $(\Gamma, r, K)$.
\end{proof}

Uniqueness in \cref{p:weighted} is asserted within $b_\kappa m \Xsf$, so
solutions growing faster than $\kappa$ are not excluded.  The homogeneity
reductions in \cref{ss:firm,ss:resource} are special cases in which
$\kappa$ is the scale variable and values are proportional to it.  Weighted
spaces also apply when values grow at most linearly in the scale variable, 
as in the renewable resource model with fixed costs in \cref{ss:resource}.

\section{Applications}\label{s:egs}

This section illustrates the theory with applications in which discounting
depends on actions and the effective one-period discount factor can exceed one.
\cref{ss:firm,ss:resource} treat models of firm
investment and renewable resource management. \cref{ss:patience} treats
investment in patience. \cref{ss:nonlin} treats max-min preferences,
where we apply the abstract theory directly to nonlinear aggregators.

\subsection{Firm Investment and Homogeneous State Reduction}\label{ss:firm}

Following the constant-returns framework of \citet{lucas1971investment},
\citet{hayashi1982tobin} and \citet{jovanovic2025robert}, we consider a firm
with installed capital $k > 0$ and a stock of growth opportunities $z \in [0,
\bar z]$. The firm chooses an investment rate $i \in \Gamma(z) \coloneq [0, z]$.
Capital evolves according to $k' = (1 - \delta + i) k$, where $\delta \in (0,
1)$ is the depreciation rate, while investment depletes the remaining growth
opportunities, so that $z' = z - i$. Net cash flow is $k r(z, i)$, where $r$ is
bounded and continuous, and $R > 0$ is the gross required return, so firm value
satisfies
\begin{equation*}
    V(k,z)
    =
    \max_{0 \le i \le z}
    \left\{
    k r(z,i) +
    \frac{1}{R} V\big((1 - \delta + i) k, z - i\big)
    \right\}.
\end{equation*}
While $V$ is unbounded in $k$, homogeneity of degree one allows us to follow
\cite{alvarez1998dynamic}, writing $V(k,z)=k v(z)$ and dividing by $k$ to obtain
\begin{equation*}
    v(z)
    =
    \max_{0 \le i \le z}
    \left\{
    r(z, i) + \frac{1 - \delta + i}{R} v(z-i)
    \right\}.
\end{equation*}
In terms of the theory from \cref{s:kernel},
this is an LDP with kernel $K(z, i, \diff z') = [(1 - \delta + i)/R] \,
\delta_{z-i}(\diff z')$, where $\delta_{z-i}$ is Dirac measure, and controlled
discount operator
\begin{equation*}
    (Dg)(z) =
    \max_{0 \le i \le z}
    \frac{1 - \delta + i}{R} g(z - i)
    \qquad (g \in \bX_+, \; z \in \Xsf).
\end{equation*}
While $v$ is now bounded, the discount factor $(1 - \delta + i)/R$ is
action-dependent and exceeds one when
$i > R - 1 + \delta$, so one-period contraction can fail.  However, depletion
of growth opportunities limits the cumulative effect of investment.  Suppose
that $R > 1 - \delta$ and let $q \coloneq (1 - \delta)/R$, so that $q < 1$.  For
any feasible investment sequence $(i_0, \dots, i_{n-1})$ from $z_0 = z$, the law of motion gives $i_0 +
\cdots + i_{n-1} = z_0 - z_n \le \bar z$, so, using $1 + x \le e^x$,
\begin{equation*}
    \prod_{t=0}^{n-1} \frac{1 - \delta + i_t}{R}
    =
    q^n \prod_{t=0}^{n-1} \left(1 + \frac{i_t}{1 - \delta} \right)
    \le
    q^n \exp \left(\frac{1}{1 - \delta} \sum_{t=0}^{n-1} i_t\right)
    \le
    \exp \left(\frac{\bar z}{1 - \delta}\right) q^n.
\end{equation*}
Since $(D^n \1)(z)$ is the maximum of the left-hand side over such sequences, we obtain
$\|D^n \1\| \le \exp(\bar z/(1-\delta)) q^n$.
On the other hand, the feasible sequence $i_t = 0$ for all $t$ yields
$(D^n \1)(z)\geq q^n$ for every $z \in [0, \bar z]$. Hence
$q^n \leq \|D^n \1\| \leq \exp(\bar z/(1-\delta))q^n$.
Taking $n$-th roots and letting $n \to \infty$, \cref{l:rate}(ii) gives
$\rho(D) = q = \frac{1-\delta}{R} < 1$.

\begin{proposition}\label{p:firm}
    The cone spectral radius of the controlled discount operator is
    \begin{equation*}
        \rho(D) = \frac{1-\delta}{R}.
    \end{equation*}
    In particular, if $R > 1 - \delta$, then all of the conclusions of
    \cref{t:main}~\textup{(a)} hold
    for the reduced firm investment problem.
\end{proposition}

\begin{proof}
    The correspondence $\Gamma(z) = [0, z]$ is nonempty, compact-valued and
    continuous, and $K$ is weak Feller, since $\int h \diff K(z, i, \cdot) =
    (1-\delta+i)h(z-i)/R$ is continuous in $(z, i)$ whenever $h$ is
    continuous.  The long-run discount condition was verified above, so the
    result follows from \cref{t:main}~\textup{(a)}.
\end{proof}

Regarding intuition, $(1-\delta)/R$ is the discount factor of a firm that never invests.
Since growth opportunities are finite, investment can raise the level of capital
but not its long-run growth rate, and hence has no effect on $\rho(D)$.  The
condition $R > 1-\delta$ requires only that the required return exceeds the
growth rate of capital in the absence of investment, whereas one-period
contraction requires $R > 1 - \delta + \bar z$.

\subsection{Renewable Resource Management with Stochastic Growth}\label{ss:resource}

We consider a stochastic renewable-resource management problem (see, e.g.,
\cite{pindyck1984uncertainty, sethi2005fishery, nkuiya2023stochastic}) with
density-independent growth, as in the
proportional-growth specifications of \cite{upmann2020harvesting},
\cite{tsujimura2004optimal} and \cite{chang2005elasticities}.  
Let $x \geq 0$ denote current biomass and $z \in \Zsf$ denote the current environmental
state, where $\Zsf$ is compact. At each date, the resource manager chooses a
harvest fraction $a \in \Gamma(z) \subset [0,1]$. Conditional on survival,
biomass evolves according to $x' = x \, g(z,a,\varepsilon')$, where $g$ is the
proportional growth factor and $(\varepsilon_t)$ is an IID
sequence of biological growth shocks, independent of the environmental
state. Thus $g$ incorporates both the effect of
current harvesting on remaining biomass and subsequent biological growth. The
environmental state $z'$ evolves according to a Markov kernel $Q(z, \cdot)$.

Following \cite{upmann2020harvesting} and \cite{polasky2011optimal}, 
we assume constant output prices and variable harvesting costs proportional
to catch.  We also allow for harvesting costs that do not scale with biomass, 
such as vessel, crew and licensing costs. Net revenue therefore takes the form
\begin{equation*}
    \Pi(x,z,a) = x r(z, a) - f(z, a),
\end{equation*}
where $r$ and $f$ are bounded and continuous. 
Let $s(z,a) \in [0,1]$ denote the probability that the resource survives to the
next period, and let $R > 1$ denote the gross interest rate. We normalize the
value following extinction to zero. The Bellman equation for total resource value
is
\begin{equation}\label{eq:original}
    V(x,z) = \max_{a\in\Gamma(z)}
    \left\{
        \Pi(x,z,a) + \frac{s(z,a)}{R} \int
        \EE\left[
            V\left(x g(z,a,\varepsilon'), z'\right)
        \right]
        Q(z,\diff z')
    \right\}.
\end{equation}

Throughout this subsection, we assume that $\Gamma$ is nonempty, compact-valued and continuous,
that $s$ is continuous, that $g$ is nonnegative, bounded and continuous, and that $Q$ is weak Feller.

In the absence of fixed costs ($f \equiv 0$), net revenue is proportional to biomass, 
and homogeneity allows us to write $V(x,z) = x v(z)$, as in \cref{ss:firm}. 
Let $\bar g(z,a) \coloneq \mathbb \EE[g(z,a,\varepsilon')]$. Substituting into the Bellman
equation and dividing by $x > 0$ yields the reduced Bellman equation
\begin{equation}\label{eq:reduced}
    v(z) = \max_{a\in\Gamma(z)}
    \left\{
        r(z,a) + \frac{s(z,a) \bar g(z,a)}{R}
        \int v(z') Q(z, \diff z')
    \right\}.
\end{equation}
Hence the reduced problem is an LDP with kernel
\begin{equation*}
    K_0(z, a, \diff z') = \frac{s(z,a) \bar g(z,a)}{R} Q(z,\diff z').
\end{equation*}
Define $\bar\beta(z) \coloneq \max_{a\in\Gamma(z)} \frac{s(z,a)\bar g(z,a)}{R}$.
Since $Q$ does not depend on the action, the associated discount operator
can be written as
\begin{equation*}
    (D_0h)(z) = \bar\beta(z) \int h(z') \, Q(z, \diff z').
\end{equation*}
Iterating gives $(D_0^n\1)(z) = \EE_z\left[ \prod_{t=0}^{n-1}\bar\beta(Z_t) \right]$.
Hence the long-run discount condition holds whenever, for some $n \in \NN$
\begin{equation}\label{eq:reslr}
    \max_{z \in \Zsf} \EE_z\left[ \prod_{t=0}^{n-1}\bar\beta(Z_t) \right] < 1.
\end{equation}
This condition permits $\bar \beta(z)>1$ in some environmental states. Thus
survival-adjusted biological growth can temporarily exceed the gross interest
rate, provided that sufficiently favorable growth conditions do not persist in the
long run. This comparison is analogous to 
the classical capital-theoretic approach to renewable-resource
management (see, e.g., \cite{clark1975economics}).

For example, suppose that the environmental state alternates 
deterministically between a good regime $G$ and a bad regime $B$. If $\bar \beta(G) > 1$ and 
$\bar \beta(G) \bar \beta(B)<1$, then one-step contraction fails, while the long-run discount condition holds with $n = 2$.

Although \eqref{eq:reslr} arises naturally from the homogeneous reduction, 
it also suffices for the general model with fixed costs \eqref{eq:original}. 
Since $|\Pi(x, z, a)| \leq c (1 + x)$ for
some constant $c$, we can work on the state space $\Xsf \coloneqq \RR_+ \times \Zsf$ with the
weight $\kappa(x, z) \coloneqq 1 + x$ and apply \cref{p:weighted}.
The discount kernel $K$ of the general model is given by
\begin{equation*}
    \int h \diff K((x, z), a, \cdot)
    = \frac{s(z, a)}{R} \int \EE \, h(x \, g(z, a, \varepsilon'), z') \,
    Q(z, \diff z').
\end{equation*}
Since $\EE \, (1 + x g(z, a, \varepsilon')) 
= 1 + x \bar g(z, a) 
\leq \max\{1, \bar g(z, a)\} (1 + x)$,
\begin{equation*}
    \frac{1}{\kappa(x,z)} \int\kappa\, \diff K((x, z), a,\cdot)
    =\frac{s(z,a)}{R} \frac{1 + x \bar g(z,a)}{1+x}
    \leq\frac{\max\{1,\|\bar g\|\}}{R}.
\end{equation*}
In particular, \eqref{eq:kappa} holds.  

Let $D$ be the controlled discount operator of $K$ and define $\xi(x,z) \coloneq x$. 
Since $D$ is order preserving and subadditive,
$D^n \xi \leq D^n \kappa \leq D^n \1 + D^n \xi$. Moreover, $D \1 \leq R^{-1} \1$, and 
hence $D^n \1 \leq R^{-n} \1$. For any nonnegative bounded function $h$ on $\Zsf$,
$(D(\xi h))(x,z) = x(D_0 h)(z)$.
Iterating gives $(D^n \xi)(x,z) = x(D_0^n \1)(z)$.
Combining these observations and noting that $\sup_{x \geq 0} \frac{x}{1+x} = 1$, we obtain
\begin{equation*}
    \|D_0^n \1\| \leq \|D^n\kappa\|_\kappa
    \leq \max\{R^{-n}, \|D_0^n \1\|\}.
\end{equation*}
Since $R > 1$, condition \eqref{eq:reslr} is equivalent to the weighted long-run discount condition
\eqref{eq:wlrd}. Thus fixed costs require no additional discounting condition.

\begin{proposition}\label{p:resource_fc}
    In the setting above, the weighted long-run discount condition
    \eqref{eq:wlrd} holds if and only if \eqref{eq:reslr} holds. Under these
    equivalent conditions, all conclusions of \cref{t:main}~\textup{(a)} hold with
    $\bmX$, $\bcX$ and $\|\cdot\|$ replaced by $b_\kappa m \Xsf$, $b_\kappa c
    \Xsf$ and $\|\cdot\|_\kappa$, where $\kappa(x, z) = 1 + x$. Moreover, if $f
    \equiv 0$, all conclusions of \cref{t:main}~\textup{(a)} hold for the reduced
    problem \eqref{eq:reduced} on $\Zsf$, and the value function of the original
    problem is given by $V^*(x,z) = x v^*(z)$.
\end{proposition}

The proof is in \cref{s:app_proofs}.

\subsection{Investment in Patience}\label{ss:patience}

Endogenous time preference provides a direct application of action-dependent
discounting. \cite{becker1997endogenous} argue that individuals can devote
resources to increasing the weight they place on future utility. 
Related models include \cite{doepke2008occupational} and 
\cite{hayashi2020investment, hayashi2026meta}, 
while \cite{alan2018fostering} provide
experimental evidence that educational interventions can foster patience.
We consider an infinite-horizon version of \cite{becker1997endogenous}
in which current investment
raises future patience, while the effectiveness of investment is stochastic.

Let $p$ denote the current stock of patience and let $a \in [0, \bar a]$ denote
investment in patience.  Patience evolves according to $p' = \phi p + a
\varepsilon'$, where $\phi \in (0, 1)$ measures persistence and
$(\varepsilon_t)$ is an IID sequence with support in $[0, \bar \varepsilon]$,
capturing uncertainty in the effectiveness of investment.  With $p_\infty
\coloneq \bar a \bar \varepsilon / (1 - \phi)$, the state space $\Xsf
\coloneq [0, p_\infty]$ is invariant, since $p' \leq \phi p_\infty + \bar a
\bar \varepsilon = p_\infty$.  Let $P(p, a, \cdot)$ denote the distribution of
$p'$ given $(p, a)$, and let the current payoff $r(p, a)$ be bounded and
continuous.  The discount factor associated with next-period patience is
$\beta(p') = \beta_0 \exp(p')$, where $\beta_0 \in (0, 1)$.  Since the units of
patience are arbitrary, we measure $p$ on a logarithmic scale.  Current
investment thus affects discounting by changing the distribution of future
patience.  The Bellman equation is
\begin{equation*}
    v(p)
    =
    \max_{0 \leq a \leq \bar a}
    \left\{
    r(p,a) +
    \int \beta(p') v(p')
    P(p, a, \diff p')
    \right\},
\end{equation*}
which is the Bellman equation of the LDP with kernel
$K(p, a, \diff p') = \beta_0 \exp(p') P(p, a, \diff p')$ and discount
operator
\begin{equation*}
    (D f)(p) = \max_{0 \leq a \leq \bar a} \int \beta_0 \exp(p') f(p') P(p, a,
    \diff p').
\end{equation*}

To characterize long-run discounting,  we seek an
exponential weight function that satisfies the drift condition.
Set $\lambda \coloneq \phi / (1 - \phi)$ and $w(p) \coloneq \exp(\lambda p)$.  
Since $\varepsilon' \geq 0$, the
maximum in $(D w)(p)$ is attained at $a = \bar a$, and since $1 + \lambda = 1 /
(1 - \phi)$ and $(1 + \lambda) \phi = \lambda$, we have
\begin{equation*}
    (D w)(p)
    = \beta_0 \exp((1 + \lambda) \phi p) \, \EE \exp((1 + \lambda) \bar a
    \varepsilon')
    = \theta w(p),
\end{equation*}
where $\theta \coloneq \beta_0 \, \EE \exp(\bar a \varepsilon' / (1 - \phi))$.
Since $\1 \leq w \leq \exp(\lambda p_\infty) \1$ on $\Xsf$, order preservation and positive homogeneity give 
$\exp(-\lambda p_\infty) \theta^n \1 \leq D^n \1 \leq \exp(\lambda p_\infty) \theta^n \1$
for all $n\geq 1$. Hence, by \cref{l:rate}(ii),
$\rho(D) = \lim_{n\to\infty}\|D^n \1\|^{1/n} = \theta$.
Thus the long-run discount condition holds if and only if
\begin{equation}\label{eq:lrd}
    \beta_0 \, \EE \exp \left( \frac{\bar a \varepsilon'}{1 - \phi}
    \right) < 1.
\end{equation}
This is compatible with failure of one-step contraction.  The maximum in $(D
\1)(p) = \beta_0 \exp(\phi p) \, \EE \exp(\bar a \varepsilon')$ is again
attained at $a = \bar a$, and the right-hand side is increasing in $p$, so
one-step contraction fails whenever
\begin{equation}\label{eq:one_step}
    \|D \1\| = \beta_0 \exp(\phi p_\infty) \, \EE \exp(\bar a \varepsilon') > 1.
\end{equation}

\begin{example}\label{eg:patience}
    Suppose that $\varepsilon' = \bar \varepsilon$ with probability $q$ and
    $\varepsilon' = 0$ with probability $1 - q$, so that $\theta = \beta_0 [1 -
    q + q \exp(\bar a \bar \varepsilon / (1 - \phi))]$.  Let $\phi = 1/2$,
    $\bar a = 0.05$, $\bar \varepsilon = 1$, $q = 0.1$ and $\beta_0 = 0.95$.
    Then $p_\infty = 0.1$, $\theta = 0.95 (0.9 + 0.1 \exp(0.1)) \approx 0.9600
    < 1$ and $\|D \1\| = 0.95 \exp(0.05) (0.9 + 0.1 \exp(0.05)) \approx 1.0038
    > 1$.  Thus the long-run discount condition holds even though one-step
    contraction fails.
\end{example}

We summarize these observations in the following result.

\begin{proposition}\label{p:patience}
    In the setting above, the cone spectral radius of $D$ is given by
    \begin{equation*}
        \rho(D) = \beta_0 \, \EE \exp(\bar a \varepsilon' / (1 - \phi)).
    \end{equation*}
    In particular, if \eqref{eq:lrd} holds, then all conclusions of
    \cref{t:main}~\textup{(a)} hold for the corresponding LDP.
\end{proposition}

\begin{proof}
    The correspondence $\Gamma(p)=[0, \bar a]$ is nonempty, compact-valued and
    continuous. Moreover, the transition kernel $P$ is weak Feller, since
    $p' = \phi p + a \varepsilon'$ is continuous in $(p, a)$ for every 
    realization of $\varepsilon'$.  Since $p' \mapsto \beta_0 \exp(p')$ is
    bounded and continuous on $\Xsf$, the kernel $K$ is weak Feller. 
    The characterization of the long-run discount condition was
    established above, so the remaining claims follow from \cref{t:main}~\textup{(a)}.
\end{proof}

\subsection{Max-Min Preferences}\label{ss:nonlin}

We now consider dynamic programs arising from ambiguity aversion and
robustness concerns (see, e.g., \cite{maccheroni2006ambiguity,
maccheroni2006dynamic, hansen2006robust}).  These are not LDPs, so
we apply the abstract theory directly.  The Bellman equation is $v(x) =
\sup_{a \in \Gamma(x)} B(x, a, v)$, with a max-min aggregator
\begin{equation}\label{eq:maxmin}
    B(x, a, v) = r(x, a) + \inf_{p \in \mathcal{P}(x, a)}
    \int \beta(x, a, x') \, v(x') \, p(\diff x'),
\end{equation}
where 
$\mathcal P(x,a)$ is a nonempty set of probability measures on $\Xsf$ for
each $(x, a)\in \Gsf$. 
Such recursions arise in dynamic extensions of max-min expected utility
\citep{gilboa1989maxmin}, notably recursive multiple-priors preferences
\citep{epstein2003recursive}, and in robust dynamic programming
\citep{iyengar2005robust, nilim2005robust}. Here $\mathcal P(x,a)$
represents ambiguity about the transition law conditional on the current state
and action. The decision maker evaluates continuation values using the worst-case
distribution in $\mathcal P(x,a)$.  In the papers listed above, future values
are discounted by a constant factor less than one.  Here the discount factor
$\beta(x, a, x')$ may depend on the current state, the current action and the
next state, and may exceed one, so one-step contraction can fail.

We suppose throughout that $\Gamma$ is nonempty, compact-valued and continuous,
and that $r \colon \Gsf \to \RR$ and $\beta \colon \Gsf \times \Xsf \to \RR_+$ are
bounded and continuous. Suppose also that $\mathcal P$ is a nonempty,
compact-valued and continuous correspondence from $\Gsf$ to the space $\mathscr
P(\Xsf)$ of probability measures on $\Xsf$, endowed with the topology of weak
convergence.  We assume that $B$ is an aggregator in the sense of
\cref{s:app_proofs}, that is, that $(x, a) \mapsto B(x, a, v)$ is Borel
measurable for each $v \in \bmX$, and we study the ADP on $\bmX$ with policy
operators $(T_\sigma v)(x) \coloneqq B(x, \sigma(x), v)$.  Let
\begin{equation}\label{eq:Kg}
    (\tilde K g)(x, a) \coloneq \sup_{p\in\mathcal P(x,a)}
    \int \beta(x,a,x')g(x')p(\diff x')
\end{equation}
and
\begin{equation}\label{eq:Dg}
    (D g)(x) = \sup_{a \in \Gamma(x)} (\tilde K g)(x, a) .
\end{equation}
The operator $D$ is order preserving and positively homogeneous.

The next result is the nonlinear analogue of \cref{t:main}~\textup{(a)}.  Since the
operator $\tilde K$ in \eqref{eq:Kg} is nonlinear, we verify uniform
$D$-contractivity directly and apply \cref{t:adp}.

\begin{proposition}\label{p:nonlin}
    If $\Delta_n<1$ for some $n\in\mathbb N$, then the max-min ADP is
    uniformly $D$-contracting, and all conclusions of \cref{t:adp} hold with
    $V = \bmX$ and $C = \bcX$.
\end{proposition}

\begin{proof}
    We first show that $(x, a) \mapsto B(x, a, v)$ is continuous on $\Gsf$
    for each $v \in \bcX$.  Fix $v\in bc\Xsf$.
    Suppose that $(x_n, a_n)\to(x, a)$ and $p_n \to p$ weakly.
    Since $\beta$ and $v$ are bounded and continuous, the functions $x'
    \mapsto \beta(x_n, a_n, x') v(x')$ converge continuously to $x' \mapsto
    \beta(x, a, x') v(x')$, so weak convergence of $p_n$ gives
    \citep[Theorem~5.5]{billingsley1968convergence}
    \begin{equation*}
        \int \beta(x_n, a_n, x') v(x') p_n(\diff x')
        \to
        \int \beta(x, a, x') v(x') p(\diff x').
    \end{equation*}
    Since $\mathcal P$ is nonempty, compact-valued and continuous, 
    Berge's maximum theorem, applied to the negative of this jointly
    continuous function of $(x, a, p)$, implies that
    \begin{equation*}
        (x,a) \mapsto \inf_{p\in\mathcal P(x,a)}
        \int \beta(x,a,x')v(x')p(\diff x')
    \end{equation*}
    is continuous on $\Gsf$. Since $r$ is continuous, it follows that
    $(x,a)\mapsto B(x,a,v)$ is continuous on $\Gsf$.  Hence, by
    \cref{l:semireg}, $C = \bcX$ is a nonempty closed subset of $V_G$ with
    $T(C) \subset C$.

    Next, $D$ in \eqref{eq:Dg}, with outer integrals for functions $g$ that
    are not Borel measurable, maps $\bX_+$ into itself and is order preserving
    and positively homogeneous, so it is a discount operator.  Since
    $\Delta_n < 1$ for some $n$, it satisfies $\rho(D) < 1$.

    Finally, fix $\sigma \in \Sigma$ and $v, w \in bm\Xsf$.  For each $x \in
    \Xsf$, setting $a = \sigma(x)$ gives
    \begin{equation*}
        |(T_\sigma v)(x)-(T_\sigma w)(x)|
        \leq \sup_{p \in \mathcal P(x,a)}
        \int \beta(x, a, x') |v(x') - w(x')| p(\diff x')
        \leq (D|v - w|)(x).
    \end{equation*}
    Hence every policy operator is $D$-contracting for the same discount operator
    $D$, so the ADP is uniformly $D$-contracting.  The result now follows
    from \cref{t:adp}.
\end{proof}

\section{Conclusion}\label{s:conclusion}

This paper develops a theory of dynamic programming in which discounting is
controlled by a discount operator whose iterates contract in the long run. Under
the discount condition $\rho(D) < 1$, we obtain the fundamental optimality
properties and geometric convergence of value function iteration, Howard policy
iteration and optimistic policy iteration.  The framework accommodates state-
and action-dependent discounting, and extends to nonlinear aggregators and
unbounded rewards. It allows for settings where discount rates are temporarily
negative (discount factors exceed one), provided that the influence of long-run
payoffs vanishes eventually. Our applications illustrate how investment, survival
and endogenous patience can generate temporary expansion without violating
long-run discounting.

Several open questions remain.  In finite models, stability of every stationary
policy is equivalent to the long-run discount condition (\cref{p:finite}). This
result appears useful and might generalize to a larger range of models. Other
natural directions include rewards that are not dominated by a weight function
\citep{ma2022unbounded}, nonlinear discounting that is not positively
homogeneous \citep{jaskiewicz2014variable, bauerle2021stochastic}, and
optimization in continuous time.

\appendix

\begingroup
\small
\renewcommand{\baselinestretch}{1.1}\selectfont
\setlength{\parskip}{0.8ex plus0.3ex minus0.3ex}

\section{Proofs}\label[appendix]{s:app_proofs}

\begin{proof}[Proof of \cref{l:rate}]
    Regarding (i), fix $g \in \bX_+$.  Since $g \leq \|g\| \, \1$, order
    preservation and positive homogeneity of $D^k$ give $D^k g
    \leq \|g\| \, D^k \1$.  Taking norms yields $\|D^k g\| \leq \Delta_k
    \|g\|$, so $\|D^k\| \leq \Delta_k$.  Since $\|\1\| = 1$, the reverse
    inequality also holds, and $\|D^k\| = \Delta_k$.

    Regarding (ii), by (i) it suffices to show that $\lim_k \Delta_k^{1/k}$
    exists and equals $\inf_k \Delta_k^{1/k}$.  Fix $m, n \geq 0$.  Since $D^n \1 \leq \Delta_n \1$, order
    preservation and positive homogeneity give $D^{m+n} \1 = D^m (D^n \1) \leq \Delta_n D^m
    \1$, so $\Delta_{m+n} \leq \Delta_m \Delta_n$.  If $\Delta_k = 0$ for some
    $k$, then $\Delta_j = 0$ for all $j \geq k$ and the claim is trivial.
    Otherwise $(\ln \Delta_k)$ is subadditive, and Fekete's lemma gives $\lim_k
    \frac{1}{k} \ln \Delta_k = \inf_k \frac{1}{k} \ln \Delta_k$.

    Regarding (iii), by (ii), $\rho(D) < 1$ if and only if $\inf_k
    \Delta_k^{1/k} < 1$, which holds if and only if $\Delta_n < 1$ for some
    $n$.

    Regarding (iv), by (iii) we can fix $n$ with $\Delta_n < 1$, choose $\lambda \in (0, 1)$
    with $\lambda \geq \Delta_n$, and set $\gamma \coloneqq \lambda^{1/n}$.  For
    $k = qn + r$ with $0 \leq r < n$, submultiplicativity gives $\Delta_k \leq
    \Delta_n^q \Delta_r \leq \lambda^{k/n - 1} \max_{0 \leq r < n} \Delta_r$,
    where $\Delta_0 = 1$.  Hence (iv) holds with $M \coloneqq \lambda^{-1}
    \max_{0 \leq r < n} \Delta_r$.
\end{proof}

\begin{proof}[Proof of \cref{l:drift}]
    Suppose first that \eqref{eq:drift} holds.  Iterating $D w \leq \theta w$
    gives $D^n w \leq \theta^n w$.  Hence $D^n \1 \leq D^n w \leq \theta^n w
    \leq c \, \theta^n \1$, so $\|D^n \1\| \leq c \, \theta^n$, which is less
    than one for large $n$.

    Conversely, by \cref{l:rate}(iii) there exists $m \in \NN$ with
    $\Delta_m < 1$.  Choose
    $\theta \in (0, 1)$ with $\theta^m \geq \Delta_m$ and set
    \begin{equation*}
        w \coloneqq \sum_{k=0}^{m-1} \theta^{-k} D^k \1,
    \end{equation*}
    which lies in $\bX_+$.  Then $w \geq
    D^0 \1 = \1$ and $w \leq c \, \1$ with $c \coloneqq \sum_{k=0}^{m-1}
    \theta^{-k} \Delta_k$.  Moreover, by subadditivity and positive
    homogeneity,
    \begin{equation*}
        D w
        \leq \sum_{k=0}^{m-1} \theta^{-k} D^{k+1} \1
        = \theta \sum_{k=1}^{m} \theta^{-k} D^{k} \1
        = \theta \left( w - \1 + \theta^{-m} D^m \1 \right)
        \leq \theta w,
    \end{equation*}
    where the last step uses $D^m \1 \leq \Delta_m \1 \leq \theta^m \1$.
\end{proof}

We next turn to the abstract theory, beginning with a preliminary result on
order preserving maps.

\begin{lemma}\label{l:stab}
    Let $\Msf$ be a closed subset of $\bmX$ and let $S$ be an order preserving
    self-map on $\Msf$ that is globally stable with fixed point $\bar u$.  If
    $u \in \Msf$ and $S u \leq u$, then $\bar u \leq u$.  If $u \in \Msf$ and
    $u \leq S u$, then $u \leq \bar u$.
\end{lemma}

\begin{proof}
    If $S u \leq u$, then, by induction and monotonicity, $S^{k+1} u = S^k (S u)
    \leq S^k u$ for all $k$, so $S^k u \leq u$ for all $k$.  Since $S^k u \to
    \bar u$ uniformly, we obtain $\bar u \leq u$.  The second claim is proved
    in the same way.
\end{proof}

\begin{proof}[Proof of \cref{l:basic}]
    Fix $w \in V_G$ and let $\sigma$ be $w$-greedy, so that $T w = T_\sigma \,
    w \in V$.  Fix $v \in V$.  For each $\tau \in \Sigma$, \eqref{eq:oc} gives
    $T_\tau \, v \leq T_\tau \, w + D|v - w| \leq T w + D|v - w|$.  Taking the
    supremum over $\tau$ yields $T_\sigma \, v \leq T v \leq T w + D|v - w|$.
    Since $T_\sigma \, v$, $T w$ and $D|v - w|$ are bounded, so is $T v$, and
    hence $T v \in \bX$.  The second claim follows from \cref{l:dc}(ii),
    applied with $\Msf = V$ and $S_\sigma = T_\sigma$.
\end{proof}

The next two results concern greedy policies.  To cover LDPs and
the nonlinear models of \cref{r:szgen,ss:nonlin} at the same time, we state
them for a general aggregator.  Let $\Gamma$ be a nonempty correspondence from
$\Xsf$ to $\Asf$ with graph $\Gsf$, and let $\Sigma$ be its set of feasible
policies.  An \navy{aggregator} is a map $B \colon \Gsf \times \bmX \to \RR$
such that $v \leq w$ implies $B(x, a, v) \leq B(x, a, w)$, and $(x, a) \mapsto
B(x, a, v)$ is bounded and Borel measurable on $\Gsf$ for each $v \in \bmX$.
The policy operators $(T_\sigma v)(x) \coloneqq B(x, \sigma(x), v)$ are then
order preserving self-maps on $\bmX$.  As in \cref{ss:gb}, the Bellman
operator of this ADP is $(Tv)(x) = \sup_{a \in \Gamma(x)} B(x, a, v)$, and
$\sigma$ is $v$-greedy if and only if $\sigma(x) \in \argmax_{a \in \Gamma(x)}
B(x, a, v)$ for all $x$.  An LDP is the case $B(x, a, v) = r(x, a)
+ \int v \diff K(x, a, \cdot)$.

\begin{lemma}\label{l:semireg}
    Let $\Gamma$ be nonempty, compact-valued and continuous, and let $B$ be an
    aggregator such that $(x, a) \mapsto B(x, a, v)$ is continuous on $\Gsf$
    whenever $v \in \bcX$.  Then $\Gsf$ is closed in $\Xsf \times \Asf$ and
    $\Sigma$ is nonempty.  Moreover, for each $v \in \bcX$, we have $Tv \in
    \bcX$ and there exists a $v$-greedy policy.
\end{lemma}

\begin{proof}
    Since $\Gamma$ is upper hemicontinuous with closed values, its graph $\Gsf$
    is closed \citep[Theorem~17.10]{aliprantis2006infinite}.  Fix $v \in \bcX$
    and let $f(x, a) \coloneqq B(x, a, v)$.  By assumption, $f$ is
    bounded and continuous on $\Gsf$.  By Berge's maximum theorem
    \citep[Theorem~17.31]{aliprantis2006infinite}, the map $x \mapsto (Tv)(x) =
    \max_{a \in \Gamma(x)} f(x, a)$ is continuous.  It is bounded since $f$ is
    bounded.  Hence $Tv \in \bcX$.

    Since $\Gsf$ is a closed subset of the metric space $\Xsf \times \Asf$, the
    Tietze extension theorem provides a bounded continuous function $\hat f$ on
    $\Xsf \times \Asf$ that agrees with $f$ on $\Gsf$.  In particular, $\hat f$
    is a Carath\'eodory function.  Since $\Gamma$ is continuous, it is weakly
    measurable \citep[Lemma~18.2]{aliprantis2006infinite}.  By the measurable
    maximum theorem \citep[Theorem~18.19]{aliprantis2006infinite}, there exists
    a Borel measurable $\sigma \colon \Xsf \to \Asf$ with $\sigma(x) \in
    \argmax_{a \in \Gamma(x)} \hat f(x, a) = \argmax_{a \in \Gamma(x)} f(x,
    a)$ for all $x \in \Xsf$.  This $\sigma$ is feasible, so $\Sigma$ is
    nonempty, and $\sigma$ is $v$-greedy.
\end{proof}

\begin{lemma}\label{l:regular}
    Let $B$ be an aggregator.  A $v$-greedy policy exists for every $v \in
    \bmX$ if either
    \begin{enumerate}
        \item[(a)] $\Gamma$ is nonempty, compact-valued and continuous, and $(x,
            a) \mapsto B(x, a, v)$ is continuous on $\Gsf$ for every $v \in
            \bmX$, or
        \item[(b)] $\Asf$ is finite and $\Gsf$ is a Borel subset of $\Xsf
            \times \Asf$.
    \end{enumerate}
\end{lemma}

\begin{proof}[Proof of \cref{l:regular}]
    Under (a), the proof of \cref{l:semireg} applies verbatim to any $v \in
    \bmX$, yielding a $v$-greedy policy.

    Under (b), write $\Asf = \{a_1, \ldots, a_m\}$ and fix $v \in \bmX$.  Since
    $\Gsf$ is Borel, each section $\Xsf_i \coloneqq \setntn{x \in \Xsf}{a_i
    \in \Gamma(x)}$ is Borel, and $g_i(x) \coloneqq
    B(x, a_i, v)$ is Borel measurable on $\Xsf_i$.  Let $\sigma(x) = a_i$, where
    $i$ is the smallest index such that $x \in \Xsf_i$ and $g_i(x) = \max_{j :
    x \in \Xsf_j} g_j(x)$.  Each set $\{\sigma = a_i\}$ is obtained from the
    Borel sets $\Xsf_j$ and the Borel functions $g_j$ by finitely many
    Boolean operations and comparisons, so $\sigma$ is Borel measurable.  By
    construction, $\sigma$ is feasible and $\sigma(x) \in \argmax_{a \in
    \Gamma(x)} B(x, a, v)$ for all $x$, so $\sigma$ is $v$-greedy.
\end{proof}

\begin{proof}[Proof of \cref{t:adp}]
    Regarding (i), each $T_\sigma$ is a $D$-contracting self-map on the closed
    set $V$, so \cref{l:dc}(i) shows that $T_\sigma$ has a unique fixed
    point in $V$ and converges geometrically on $V$.

    Regarding (ii) and (iii), since $C$ is a nonempty subset of $V_G$ and $T(C)
    \subset C$, \cref{l:basic} shows that $T$ is $D$-contracting on $C$.  Since
    $C$ is closed, \cref{l:dc}(i) shows that $T$ is eventually sup-norm
    contracting on $C$ and converges geometrically on $C$ to its unique fixed
    point $\bar v$ in $C$.  It remains to show that $\bar v = v^*$ and that
    (ii) holds.  Since $\bar v \in C \subset V_G$, there is a $\bar v$-greedy
    policy $\bar \sigma$.  Then $T_{\bar \sigma} \, \bar v = T \bar v = \bar
    v$, so $\bar v = v_{\bar \sigma}$ by (i).  For any $\tau \in \Sigma$,
    $T_\tau \, \bar v \leq T \bar v = \bar v$, so \cref{l:stab}, applied with
    $\Msf = V$, gives $v_\tau \leq \bar v$.  Hence $v^* = \bar v = v_{\bar
    \sigma} \in C$ and $\bar \sigma$ is optimal, which proves (B1).  For (B2),
    if $v \in V$ and $T v = v$, then $T$ is $D$-contracting on the closed
    $T$-invariant set $\{v, v^*\}$ by \cref{l:basic}, so $v = v^*$ by
    \cref{l:dc}(i).  For (B3), if $\sigma$ is optimal, then $T_\sigma \, v^* =
    v_\sigma = v^* = T v^*$, so $\sigma$ is $v^*$-greedy; conversely, if
    $\sigma$ is $v^*$-greedy, then $T_\sigma \, v^* = T v^* = v^*$, so
    $v_\sigma = v^*$ by (i).

    Regarding (iv), let $(\sigma_k)$ satisfy \eqref{eq:hpi}, write $u_k
    \coloneqq v_{\sigma_k}$, and let $\bar \sigma$ be the optimal policy found
    above.  For $k \geq 1$, the greedy property gives $T_{\sigma_k} u_{k-1}
    \geq T_{\sigma_{k-1}} u_{k-1} = u_{k-1}$, so $u_{k-1} \leq u_k$ by
    \cref{l:stab}.  Hence $u_k = T_{\sigma_k} u_k \geq T_{\sigma_k}
    u_{k-1} \geq T_{\bar \sigma} \, u_{k-1}$, and since $u_k \leq v^* =
    T_{\bar \sigma} \, v^*$,
    \begin{equation}\label{eq:hpistep}
        0 \leq v^* - u_k \leq T_{\bar \sigma} \, v^* - T_{\bar \sigma} \, u_{k-1}
        \leq D |v^* - u_{k-1}|,
    \end{equation}
    where the last step uses \eqref{eq:oc}.  Iterating \eqref{eq:hpistep}, and
    using order preservation and positive homogeneity of $D$, gives $0 \leq
    v^* - u_k \leq \|v^* - u_0\| \, D^k \1$.  Taking norms and applying
    \cref{l:rate}(iv) completes the proof.
\end{proof}

\begin{proof}[Proof of \cref{t:adpreg}]
    By regularity, for each $v \in V$ there is a $v$-greedy $\sigma$, so that
    $Tv = T_\sigma \, v \in V$.  Hence $T$ is a self-map on $V$ and $V_G = V$,
    so the hypotheses of \cref{t:adp} hold with $C = V$.  In particular, $T$
    converges geometrically on $V$ to $v^*$.

    Regarding (i), fix an initial policy $\sigma_0$.  By \cref{t:adp}(i),
    $v_{\sigma_0} \in V$, and by regularity there is a $v_{\sigma_0}$-greedy
    policy $\sigma_1$.  Repeating the argument shows that an HPI sequence
    exists, and convergence follows from \cref{t:adp}(iv).

    Regarding (ii), fix $m \in \NN$.  Given $v_{k-1} \in V$, regularity gives a
    $v_{k-1}$-greedy policy $\sigma_k$, and $v_k = T_{\sigma_k}^m v_{k-1} \in V$
    because $T_{\sigma_k}$ is a self-map on $V$.  Hence an OPI sequence exists
    from every $v_0 \in V$.  To prove the convergence claim, let $U \coloneqq
    \setntn{v \in V}{v \leq Tv}$.  For $v \in U$, let $\sigma$ be the $v$-greedy policy
    used in \eqref{eq:opi} and set $W v \coloneqq T_\sigma^m v$.  We claim that,
    for $v \in U$,
    \begin{equation}\label{eq:wprop}
        T v \leq W v \leq v^*
        \quad \text{and} \quad
        W v \in U.
    \end{equation}
    To see this, note that $v \leq Tv = T_\sigma \, v$, so iterating with the
    order preserving map $T_\sigma$ shows that $(T_\sigma^j v)_{j \geq 0}$ is
    increasing.  Hence $T v = T_\sigma \, v \leq T_\sigma^m v = W v$.  Also, $v
    \leq T_\sigma \, v$ implies $v \leq v_\sigma$ by \cref{l:stab}, so $W v =
    T_\sigma^m v \leq T_\sigma^m v_\sigma = v_\sigma \leq v^*$.  Finally, $T(W v)
    \geq T_\sigma (T_\sigma^m v) = T_\sigma^{m+1} v \geq T_\sigma^m v = W v$, so
    $W v \in U$.

    Now let $v_0 \in U$ and let $v_k = W v_{k-1}$ as in \eqref{eq:opi}.  By
    \eqref{eq:wprop}, every $v_k$ lies in $U$, and $v_{k-1} \leq T v_{k-1} \leq
    v_k \leq v^*$, so $(v_k)$ is increasing and bounded above by $v^*$.  We
    claim that $T^k v_0 \leq v_k$ for all $k$.  This is trivial for $k = 0$.  If
    it holds at $k - 1$, then, since $T$ is order preserving,
    $T^k v_0 = T(T^{k-1} v_0) \leq T v_{k-1} \leq W v_{k-1} = v_k$.  Hence $0
    \leq v^* - v_k \leq v^* - T^k v_0$ for all $k$, and the geometric rate
    follows from geometric convergence of $T$ on $V$, since $\|v^* - T^k v_0\|
    \leq M \gamma^k \|v^* - v_0\|$ with $M$ and $\gamma$ as in
    \cref{l:rate}(iv).
\end{proof}

The final lemma is used in the proof of \cref{p:dkcomp}.

\begin{lemma}\label{l:dkmeas}
    Let $K$ be a kernel from $\Gsf$ to $\Xsf$.
    \begin{enumerate}
        \item[(a)] If $\Gamma$ is nonempty, compact-valued and continuous and $K$
            is weak Feller, then $D$ maps $\bcX_+$ into itself, and the
            supremum in \eqref{eq:dk} is attained for every $g \in \bcX_+$.
        \item[(b)] If $\Asf$ is finite and $\Gsf$ is Borel, then $D$ maps
            $\bmX_+$ into itself.
    \end{enumerate}
    In either case, $D^k \1$ is Borel measurable for every $k \geq 0$.
\end{lemma}

\begin{proof}
    Under (a), fix $g \in \bcX_+$.  By the weak Feller property, $f(x, a)
    \coloneqq \int g \diff K(x, a, \cdot)$ is bounded and continuous on
    $\Gsf$, so Berge's maximum theorem implies that the supremum in
    \eqref{eq:dk} is attained and that $D g$ is continuous.  Under (b), write
    $\Asf = \{a_1, \ldots, a_m\}$ and let $\Xsf_i \coloneqq \setntn{x}{a_i \in
    \Gamma(x)}$, which is Borel.  For $g \in \bmX_+$, each $x \mapsto \int g
    \diff K(x, a_i, \cdot)$ is Borel on $\Xsf_i$, and $D g$ is the pointwise
    maximum of finitely many such functions over the indices $i$ with $x \in
    \Xsf_i$.  Hence $D g$ is Borel.  In both cases $\1$ lies in the relevant
    set, so the final claim follows by induction.
\end{proof}

The next proof concerns the renewable resource model of \cref{ss:resource}.

\begin{proof}[Proof of \cref{p:resource_fc}]
    By the discussion preceding \cref{p:resource_fc}, \eqref{eq:kappa} holds and
    \eqref{eq:wlrd} and \eqref{eq:reslr} are equivalent.
    We verify the conditions of \cref{p:weighted}(ii).
    The correspondence $(x, z) \mapsto \Gamma(z)$ is nonempty, compact-valued and continuous on $\Xsf$,
    $\kappa$ is continuous, and $\Pi$ is continuous with $|\Pi| \leq c
    \kappa$.  Let $f_0 \in b_\kappa \Xsf$ be continuous, so that $|f_0(x, z)|
    \leq c_0 (1 + x)$ for some $c_0$, and let $F(x, z, a, z') \coloneqq \EE \,
    f_0(x g(z, a, \varepsilon'), z')$.  Since $g$ is bounded, the integrand is
    bounded on bounded sets of $x$, so dominated convergence shows that $F$ is
    continuous.  If $(x_n, z_n, a_n) \to (x, z, a)$, then the functions $F(x_n,
    z_n, a_n, \cdot)$ are uniformly bounded and converge continuously to $F(x,
    z, a, \cdot)$, while $Q(z_n, \cdot) \to Q(z, \cdot)$ weakly, so $\int F(x_n,
    z_n, a_n, z') Q(z_n, \diff z') \to \int F(x, z, a, z') Q(z, \diff z')$
    \citep[Theorem~5.5]{billingsley1968convergence}.  Since $s$ is continuous,
    $(x, z, a) \mapsto \int f_0 \diff K((x, z), a, \cdot)$ is continuous.  The weighted-space
    conclusions now follow from \cref{p:weighted}(ii).

    When \(f\equiv0\), boundedness and continuity of $g$ imply that $\bar g$ is bounded and continuous. Since $s$ is continuous and $Q$ is weak Feller, $K_0$ is weak Feller. 
    The long-run discount condition follows from \eqref{eq:reslr}, so \cref{t:main}~\textup{(a)} 
    applies to the reduced problem \eqref{eq:reduced}. 
    Moreover, $V(x,z) \coloneq x v^*(z)$ belongs to 
    $b_\kappa c \Xsf$ and solves the original Bellman equation. 
    By uniqueness, $V^*(x,z) = x v^*(z)$.
\end{proof}

\section{Arbitrarily Durable Capital}\label[appendix]{ss:durable}

The uniform $D$-contraction condition used in \cref{t:main} is uniform
across actions and policies.  It is natural to entertain the possibility that
this condition could be weakened by assuming instead that each individual policy
operator is $D$-contracting.  The example in this section shows that the weaker
condition is not enough for \cref{t:main}.

We consider a firm with capital stock $k>0$. In each period the firm chooses a
capital technology indexed by $a \in \{2, 3, \cdots\}$. Technology $a$ has depreciation
rate $1/a$, so that one unit of installed capital produces
$k' = \left(1 - \frac{1}{a}\right) k$ units of capital next period. 
Technologies with larger $a$ are therefore increasingly durable. Let current
profit be homogeneous in capital, $\Pi(k, a)=k r(a)$, where $r$ is bounded.
Writing $V(k) = k v$, the Bellman equation becomes
\begin{equation*}
    v = \sup_{a\in \{2, 3, \cdots\}}
    \left\{
    r(a) + \left(1 - \frac{1}{a}\right) v
    \right\}.
\end{equation*}
For a stationary policy that always uses technology $a$, the associated kernel
operator is
\begin{equation*}
    K_a v = \left(1 - \frac{1}{a}\right) v.
\end{equation*}
Hence, $\rho(K_a) = 1 - \frac{1}{a} < 1$ for every stationary policy $a$.
Thus every fixed technology generates a stable policy operator: the policy
operator $T_a v = r(a) + (1 - 1/a) v$ is $D_a$-contracting, where $D_a$ is
multiplication by $1 - 1/a$, and has fixed point $v_a = a \, r(a)$.  If, for
example, $r \equiv 1$, then $v^* = \sup_a v_a = \infty$, so no optimal policy
exists, and the Bellman equation has no bounded solution, since its
right-hand side equals $1 + \max\{v, v/2\}$.

There is nevertheless no common discount operator with $\rho < 1$.  Indeed, suppose that the
problem were uniformly $\hat D$-contracting for some discount operator $\hat
D$, so that $\rho(\hat D) < 1$.  Since $T_a v - T_a w = K_a (v - w)$, taking
$v = g \in \bmX_+$ and $w = 0$ in \eqref{eq:oc} gives
\begin{equation*}
    K_a g \leq \hat D g
    \quad
    \text{for all } a \in \{2, 3, \cdots\}
    \text{ and } g \in \bmX_+.
\end{equation*}
Then $\hat D \1 \geq \sup_{a \in \{2, 3, \cdots\}} K_a \1 = \1$, and since $\hat D$ is order
preserving, $\hat D^n \1 \geq \1$ for every $n$.  This contradicts $\rho(\hat D)
< 1$, so the problem is not uniformly $\hat D$-contracting for any
discount operator $\hat D$.

The economic issue is uniformity. Every fixed capital technology depreciates
at a strictly positive rate, but the available technologies contain increasingly
durable capital goods, with depreciation rates converging to zero. Hence
$\sup_{a \in \{2, 3, \cdots\}} \rho(K_a) = 1$,
even though $\rho(K_a)<1$ for every individual technology. Policy-by-policy
stability therefore gives no uniform control over continuation
values.

Regularity does not help.  With $r(a) = 1/\sqrt a$, a $v$-greedy policy
exists for every $v \in \RR$: for $v \leq 0$, the map $a \mapsto 1/\sqrt a -
v/a$ is decreasing, so $a = 2$ is optimal, while for $v > 0$ it equals
$(\sqrt a - v)/a$, which is positive for $a > v^2$ and tends to zero, so its
maximum is attained.  Yet $v_a = \sqrt a \to \infty$, so $v^* = \infty$.

In this example the action set is not compact, so the conditions of
\cref{t:main}~\textup{(a)} fail.  Compactness excludes this particular example:
if the action set is compactified as $\setntn{1/k}{k \geq 2} \cup \{0\}$ and
the discount factor is required to be continuous in the action, the limit
action has discount factor one, and the corresponding policy is not stable.
Whether stability of each policy operator suffices under the conditions of
\cref{t:main}~\textup{(a)} is an open question, discussed in
\cref{s:conclusion}.

\endgroup

\bibliographystyle{ecta}
\bibliography{localbib}

\end{document}